\documentclass[11pt,reqno]{amsart}
\usepackage[a4paper,hmargin=25mm,vmargin=26mm,headheight=15pt,headsep=14pt]{geometry}
\usepackage[T1]{fontenc}
\usepackage{lmodern,amssymb}
\usepackage[sc,noBBpl]{mathpazo}
\usepackage{microtype}
\usepackage{booktabs,fancyhdr,etoolbox}
\usepackage{xcolor,tikz,needspace}
\definecolor{linkblue}{HTML}{075ED5}
\definecolor{citered}{HTML}{D12639}
\usepackage{hyperref}
\hypersetup{
  colorlinks=true,
  linktoc=all,
  linkcolor=linkblue,
  citecolor=citered,
  urlcolor=linkblue,
  pdftitle={Matchings, restriction exponents and flag-accuracy of Weyl arrangements},
  pdfauthor={Tan Nhat Tran}
}
\newcommand{\A}{\mathcal A}
\newcommand{\B}{\mathcal B}
\newcommand{\R}{\mathbb R}
\newcommand{\rk}{\operatorname{rank}}
\newcommand{\htroot}{\operatorname{ht}}
\newcommand{\Span}{\operatorname{span}}
\newtheorem{theorem}{Theorem}[section]
\newtheorem{lemma}[theorem]{Lemma}
\newtheorem{proposition}[theorem]{Proposition}
\newtheorem{corollary}[theorem]{Corollary}
\theoremstyle{definition}
\newtheorem{example}[theorem]{Example}
\newtheorem{remark}[theorem]{Remark}
\numberwithin{equation}{section}
\makeatletter
\renewcommand{\@settitle}{%
  \begin{center}
    \fontsize{19}{21}\selectfont\bfseries\@title\par
  \end{center}}
\renewcommand{\@setauthors}{%
  \begin{center}
    \vspace{.68\baselineskip}
    \large\scshape\authors\par
  \end{center}}
\patchcmd{\abstract}{\normalfont\Small}{\normalfont\small}{}{}

\renewcommand{\section}{\@startsection{section}{1}{\z@}
  {1.45\linespacing \@plus .3\linespacing \@minus .2\linespacing}
  {.65\linespacing}{\normalfont\fontsize{13}{15}\selectfont\scshape\centering}}
\renewcommand{\subsection}{\@startsection{subsection}{2}{\z@}
  {.9\linespacing \@plus .2\linespacing \@minus .1\linespacing}
  {.3\linespacing}{\normalfont\large\bfseries}}
\renewcommand{\l@section}{\@tocline{1}{.45\baselineskip}{0pt}{}{\bfseries}}
\renewcommand{\l@subsection}{\@tocline{2}{.06\baselineskip}{1.7pc}{3em}{}}
\patchcmd{\@tocline}{\hfil\hbox}{%
  \kern.65em{\color{black!32}\leaders\hbox to .52em{\hss\mdseries.\hss}\hfill}\hbox}{}{}
\makeatother

\makeatletter
\@namedef{subjclassname@2020}{%
  \textup{2020} Mathematics Subject Classification}
  
\title[Matchings and flag-accuracy of Weyl arrangements]
  {Matchings, restriction exponents and\\flag-accuracy of Weyl arrangements}

\author{Tan Nhat Tran}
\let\authorname\authors
\let\runningtitle\shorttitle
\address{Tan Nhat Tran, School of Mathematics and Statistics,
  HNP--LAMA,\newline
  \hspace*{\parindent}Central South University, Changsha 410083, Hunan Province, China.}
\email{trannhattan157@gmail.com}

\date{\today}

\definecolor{mapink}{HTML}{193642}
\definecolor{mapteal}{HTML}{16675B}
\definecolor{mapplum}{HTML}{684678}
\tikzset{
 root/.style={circle,minimum size=5.7mm,inner sep=0pt,draw=mapink,
    line width=.73pt,fill=white,font=\small\sffamily},
 chosen/.style={root,draw=mapteal,fill=mapteal,text=white},
 inP/.style={root,draw=mapink!75,fill=mapink!16},
 bond/.style={line width=.86pt,draw=mapink!65},
 matched/.style={line width=2.6pt,draw=mapteal}}
\newcommand{\Dsixgraphs}{%
 \foreach \panel in {0,8}{
  \begin{scope}[xshift=\panel cm]
  \foreach \i in {1,2,3,4}{\coordinate (v\i) at ({.63+1.46*(\i-1)},0);}
  \coordinate (v5) at (6.56,.58);
  \coordinate (v6) at (6.56,-.58);
  \draw[bond] (v1)--(v2)--(v3)--(v4)--(v5) (v4)--(v6);
  \ifnum\panel=0
    \draw[matched] (v2)--(v3) (v4)--(v5);
    \foreach \i in {1,2,4,6}{\node[root] at (v\i) {\i};}
    \foreach \i in {3,5}{\node[chosen] at (v\i) {\i};}
    \node at (3.64,-1.17) {$b(\{3,5\})=2$};
  \else
    \draw[matched,draw=mapplum] (v4)--(v5);
    \foreach \i in {1,2,3,4}{\node[root] at (v\i) {\i};}
    \foreach \i in {5,6}{\node[chosen,draw=mapplum,fill=mapplum] at (v\i) {\i};}
    \node at (3.64,-1.17) {$b(\{5,6\})=1$};
  \fi
  \end{scope}}
}
\newcommand{\Eeightgraphs}{%
 \foreach \panel in {0,8}{
  \begin{scope}[xshift=\panel cm]
  \foreach \i/\j in {1/0,3/1,4/2,5/3,6/4,7/5,8/6}{
   \coordinate (d\i) at ({.47+1.07*\j},0);}
  \coordinate (d2) at (2.61,1.02);
  \draw[bond] (d1)--(d3)--(d4)--(d5)--(d6)--(d7)--(d8) (d4)--(d2);
  \draw[matched] (d2)--(d4) (d5)--(d6);
  \ifnum\panel=0
    \draw[matched] (d7)--(d8);
    \node[chosen] at (d7) {7};
    \node[root] at (d8) {8};
    \node at (3.68,-.77) {$S=\{2,5,7\},\quad r=3$};
  \else
    \foreach \i in {7,8}{\node[inP] at (d\i) {\i};}
    \node at (3.68,-.77) {$S=\{2,5\},\quad r=2$};
  \fi
  \foreach \i in {2,5}{\node[chosen] at (d\i) {\i};}
  \foreach \i in {4,6}{\node[root] at (d\i) {\i};}
  \foreach \i in {1,3}{\node[inP] at (d\i) {\i};}
  \end{scope}}
}
\begin{document}

\begin{abstract}
We give a uniform proof of flag-accuracy for Weyl arrangements.
We order the simple roots so that successive restrictions to their
hyperplanes remove the exponents in decreasing order. For an irreducible
root system the construction uses only the underlying graph of the
Dynkin diagram. In this case we determine the exponents of every
restriction of type $A_1^q$. Choose a base in which the flat is defined
by $q$ mutually orthogonal simple roots. Let $b$ be the largest number
of these roots that can be matched to distinct neighbors.
The restriction omits the $b$ largest exponents and $q-b$ copies of
half the Coxeter number. We prove that every such restriction is
flag-accurate. Moreover, an $r$-dimensional flat of this type lies on
a flag witnessing flag-accuracy of the original arrangement if and
only if the restriction has the $r$ smallest exponents of the original
arrangement.
\end{abstract}
\maketitle
\moveright3pc\vbox{%
  \advance\hsize by -6pc
  \linewidth=\hsize
  \tableofcontents\par\unskip}
\newpage

\section{Introduction}

Restrict an irreducible Weyl arrangement to any one of its hyperplanes.
By a theorem of Orlik, Solomon and Terao \cite[Thm.~1.12]{OST}, this
removes the largest exponent. Which hyperplane should we choose next?
In type $D_6$, even if the first two simple roots are orthogonal, the
second restriction may remove either the next largest exponent $7$ or
the exponent $5$ (Example~\ref{d6}). The answer depends on whether
the two vertices of the Dynkin diagram can be matched to distinct
neighbors.

The same principle works for any number of mutually orthogonal simple
roots. Each root covered by a maximum matching from the chosen
vertices accounts for one of the largest exponents. Each root left
unmatched accounts for one copy of half the Coxeter number. We also
ask when a prescribed flat can occur in a flag along which the
exponents are removed in decreasing order. For flats defined by
mutually orthogonal simple roots, the same matching answers this
question.

Let $\Phi$ be a reduced crystallographic root system of rank $\ell$ spanning a Euclidean
space $V$. Fix a positive system $\Phi^+$ with base $\Delta$. Let $e_1\le\cdots\le e_\ell$
be the exponents of the Weyl group $W$ of $\Phi$. Put
\[
 \A=\A(\Phi)=\{H_\alpha\mid\alpha\in\Phi^+\},
 \qquad H_\alpha=\{x\in V\mid(\alpha,x)=0\}.
\]
Let $L(\A)$ be the set of flats of $\A$, that is, intersections of hyperplanes in $\A$,
including $V$. The restriction of $\A$ to $X\in L(\A)$ is $\A^X=\{X\cap H\mid H\in\A,\
X\not\subseteq H\}$.

Orlik, Solomon and Terao \cite[Conj.~1.14]{OST} asked the following
question for irreducible Coxeter arrangements. For each $1\le r\le\ell$,
is there an $r$-dimensional flat $Y_r$ such that $\A^{Y_r}$ is free
with exponents $e_1,\ldots,e_r$?
M\"ucksch and R\"ohrle \cite[Thms.~1.6, 4.3 and Rem.~1.7(i)]{MR}
gave a uniform proof of this property, called \emph{accuracy}, for
Weyl arrangements. They choose roots of a fixed height depending on $r$.

Accuracy allows us to choose the flats $Y_r$ separately.
Can we choose them to form a single flag
$Y_1\subset\cdots\subset Y_\ell=V$?
This is the stronger property of \emph{flag-accuracy}
\cite[Def.~1.1(v)]{MRT}. We call such a flag a \emph{witness}
and put $Y_0=\{0\}$.

Write $\chi(\B,t)$ for the characteristic polynomial of an arrangement
$\B$ and $\exp(\B)$ for its multiset of exponents when $\B$ is free.
A complete flag of flats is a \emph{divisional flag} if
$\chi(\A^{Y_{r-1}},t)$ divides $\chi(\A^{Y_r},t)$ for $2\le r\le\ell$.
An arrangement admitting such a flag is \emph{divisionally free}
\cite[Thm.~1.3 and Def.~1.5]{AbeDiv}, \cite[Def.~1.2]{MRT}.
Along a witness, the step from $Y_r$ to $Y_{r-1}$ removes the
largest remaining exponent $e_r$. Thus Terao's factorization
theorem \cite{Ter81} gives
\[
  \chi(\A^{Y_r},t)=(t-e_r)\chi(\A^{Y_{r-1}},t)
                      \qquad(2\le r\le\ell).
\]
Thus flag-accuracy implies both accuracy and divisional freeness,
with the same flag witnessing both properties.
An arrangement can have both properties without being flag-accurate
\cite[Rem.~1.3(i) and Example~5.5]{MRT}.

M\"ucksch, R\"ohrle and Tran \cite[Cor.~1.7]{MRT} proved flag-accuracy
for all Coxeter arrangements. Their proof uses the classification of
divisionally free reflection arrangements and the known exponents of
restrictions \cite[\S4.1]{MRT}, \cite[proof of Thm.~5.8]{MR}.
To our knowledge, we give the first uniform proof for Weyl arrangements.
Our construction works for any given base.

\begin{theorem}\label{main}
There is an ordering $\alpha_1,\ldots,\alpha_\ell$ of $\Delta$ such that, for $0\le
k\le\ell-1$, the restriction of $\A$ to $X_k=\bigcap_{i=1}^k H_{\alpha_i}$ is free with
\[
              \exp(\A^{X_k})=(e_1,\ldots,e_{\ell-k}).
\]
\end{theorem}

We call such a flag a \emph{simple-root witness}. Every complete
flag of flats is $W$-conjugate to one defined by simple roots
\cite[Prop.~2.4]{JV}. Since conjugation preserves exponents, existence
also follows from the classification in \cite[Thm.~4.1 and Cor.~1.7]{MRT}.
An earlier unpublished draft of the joint work \cite{MRT} gave
simple-root witnesses case by case.

For irreducible $\Phi$ we use only the underlying graph of the Dynkin
diagram to order $\Delta$. For products we merge the orders by
comparing the remaining exponents of the factors.

\bigskip
\noindent\textit{Restriction exponents.}
For $X\in L(\A)$ put $\Phi_X=\Phi\cap X^\perp$. We say that $X$ has type $T$ if $\Phi_X$ has
type $T$ \cite[Def.~1.2]{ATT}. For $P\subseteq\Delta$ put $X_P=\bigcap_{\alpha\in
P}H_\alpha$, with $X_\varnothing=V$. Then $P$ is a base of $\Phi_{X_P}=\Phi\cap\Span_\R P$
\cite[Ch.~VI, \S1, no.~7, Cor.~4 to Prop.~20]{Bou}.

Orlik and Solomon \cite{OS} computed the characteristic polynomials of
restrictions of Coxeter arrangements. Orlik and Terao \cite[Thm.~1.1]{OT93} proved their
freeness, and Douglass \cite[Cor.~6.1]{Dou} gave a uniform proof in the
Weyl case. The Orlik--Solomon exponents of $X$, that is, the
exponents of $\A^X$, occur in the enumeration of faces of generalized
cluster complexes by $W$-orbits of flats \cite[Cor.~7.3]{DJV}.
Can we read them from the roots defining $X$?

For restrictions of type $A_1^2$, Abe, Terao and Tran
\cite[Thms.~1.5 and~1.6]{ATT} determined the exponents
and gave bases of logarithmic derivations.

Let $\Gamma$ be the underlying graph of the Dynkin diagram. A set
$I\subseteq\Delta$ is \emph{independent} if its vertices are pairwise
nonadjacent, or equivalently, its roots are mutually orthogonal.
A vertex of the induced subgraph $\Gamma[P]$ is \emph{isolated} if it
has no neighbor in $P$.

A \emph{matching} is a set of pairwise disjoint edges. It \emph{covers}
their endpoints. Write $\nu(G)$ for the maximum size of a matching in $G$.
For independent $I$ let $\Gamma_I$ be the subgraph of $\Gamma$ with
vertex set $\Delta$ and edges joining $I$ to $\Delta\setminus I$. Put
\[
                 b_\Gamma(I)=b(I):=\nu(\Gamma_I).
\]

\begin{theorem}\label{restrictions}
Let $\Phi$ be irreducible with Coxeter number $h$ and let $P\subseteq\Delta$.
\begin{enumerate}
\item[\upshape(i)] Suppose that $P$ consists of $q$ mutually orthogonal roots. Then
$\A^{X_P}$ is free with
\[
 \exp(\A^{X_P})=\{e_1,\ldots,e_{\ell-b(P)}\}
    \setminus\{\underbrace{h/2,\ldots,h/2}_{q-b(P)}\}.
\]
\item[\upshape(ii)] Put $r=\dim X_P=\ell-|P|$. Suppose that we can choose $r$ isolated
vertices of $\Gamma[P]$ forming a set $S$ with $b_\Gamma(S)=r$. Then $\A^{X_P}$ is free with
exponents $e_1,\ldots,e_r$.
\end{enumerate}
\end{theorem}

The number of copies of $h/2$ omitted in (i) has a geometric
interpretation. By Proposition~\ref{size}, $q-b(P)$ is the dimension
of the intersection of $X_P^\perp$ with the $(-1)$-eigenspace of
the Coxeter element associated with a bipartition of $\Gamma$.

Every flat of type $A_1^q$ is conjugate to some $X_P$ as in (i).
The cases $q=1,2$ recover the exponent formulas of
\cite[Thm.~1.12]{OST} and \cite[Thm.~1.5]{ATT}.

At the end of their introduction, Abe, Terao and Tran \cite{ATT}
suggested that Green's strongly orthogonal sets
\cite[Def.~4.4.1]{Gre} should describe the exponents of $A_1^q$
restrictions for arbitrary $q$. Corollary~\ref{RO} gives such a
description. In the formula in (i), we may replace $b(P)$ by
the largest cardinality of a subset of $P$ containing no
strongly orthogonal subset. These two numbers can differ, but even in that case
the two formulas give the same multiset of exponents
(see Remark~\ref{greenexamples}). We also show that Green's condition
for a set of at most $\ell/2$ mutually orthogonal simple roots can be
checked on the simple roots alone (Proposition~\ref{greensimple}).

In (ii), the matching condition is sufficient but need not be necessary
(Example~\ref{e8}). Under this condition we can even construct a
simple-root witness for the given base containing both $X_S$ and $X_P$
(Corollary~\ref{twoflats}).

\bigskip
\noindent\textit{Prescribing a flat.}
Is $\A^{X_P}$ flag-accurate? Does $X_P$ lie on a witness for $\A$?
The distinction is important. Only the second question requires that
the exponents of $\A^{X_P}$ be the smallest $\dim X_P$ exponents of $\A$.

Is this condition sufficient? For flats of type $A_1^q$ the answer is
yes. For other flats it can fail in every type $D_\ell$ with $\ell\ge5$,
even when $\A^{X_P}$ is itself flag-accurate (Example~\ref{dnflat}).

\Needspace{6\baselineskip}
\begin{theorem}\label{extension}
Let $\Phi$ be irreducible and let $P\subseteq\Delta$ consist of $q$
mutually orthogonal roots.
Put $s:=\nu(\Gamma)$.
Then $\A^{X_P}$ is flag-accurate.
Moreover, the following conditions are equivalent.
\begin{enumerate}
\item[\upshape(a)] $X_P$ lies on a witness for $\A$.
\item[\upshape(b)] $\exp(\A^{X_P})=\{e_1,\ldots,e_{\ell-q}\}$.
\item[\upshape(c)] $b(P)=\min\{q,s\}$.
\end{enumerate}
\end{theorem}

If $q\le s$, condition (c) asks for a matching covering $P$. If $q\ge s$,
it asks for a maximum matching each of whose edges meets $P$.
In particular, any reflecting hyperplane ($q=1$) can be prescribed as the
first hyperplane of a witness. This may require a change of base
(Remark~\ref{fixedbase}).

The classification in \cite[Thm.~4.4]{MRT} implies flag-accuracy
of all restrictions of Coxeter arrangements. Our uniform proof for
$A_1^q$ uses the fact that every abelian parabolic subgroup of a finite
Coxeter group lies in one of maximum rank (Lemma~\ref{overlap}).

\bigskip
\noindent\textit{Method of proof.}
Following Abe, Terao and Tran \cite[\S\S3--4]{ATT}, we first count
hyperplanes. The difficulty in higher codimension is that the local
root systems in the count can have arbitrarily large rank
\cite[Rem.~3.15]{ATT}. Proposition~\ref{comparison} compares two
restrictions by canceling the contributions of certain irreducible
components of these systems.

We use two operations on an independent set $P$, each preserving
independence. Adjoining a vertex without increasing $b(P)$ removes
$h/2$ hyperplanes (Corollary~\ref{drop}). Moving a vertex to a
neighbor leaves the number of hyperplanes unchanged
(Corollary~\ref{slide}). The two flats in the second operation need
not be conjugate. The equality follows because the two vertices lie
in the same component of a root subsystem determined by the vertices
that stay fixed (Proposition~\ref{step2}).

For $1\le q\le s$, M\"ucksch and R\"ohrle's theorem \cite[Thm.~4.3]{MR}
gives one independent set of size $q$ with the required count
(Lemma~\ref{existence}). We show that a matching covers this set.
A theorem on sliding tokens on trees \cite[Lem.~6]{tree} then lets
us pass to every independent set of size $q$ covered by a matching
(Lemma~\ref{matched}).

For general $P$ in Theorem~\ref{restrictions}(i), start with the
$b(P)$ vertices of $P$ covered by a maximum matching in $\Gamma_P$.
Adjoining the remaining vertices of $P$ leaves the matching number
unchanged, so the count decreases by $h/2$ at each step. In part (ii)
the matching makes the sum in Proposition~\ref{comparison} vanish.
This gives the two counts in Proposition~\ref{counts}.

We then verify these counts in the localizations required by Abe's
deletion theorem (Theorem~\ref{deletion}). Lemma~\ref{reduction} reduces
the calculation to one component. For part (ii), Lemma~\ref{inherit}
shows that the matching condition passes to this component.
Terao's addition--deletion theorem gives the exponents.
We also obtain bases of logarithmic derivations along the entire flag
by restricting a single basis (Proposition~\ref{jac}).

The proofs of Theorems~\ref{main}--\ref{extension} use neither the
classification of root systems nor tables of restriction exponents.
We use the fact that $\Gamma$ is a tree for irreducible $\Phi$ and,
in Lemma~\ref{overlap}, the word property for Coxeter groups.
Remark~\ref{heightformula} proves the local--global formula for heights
without the rank-three verification in \cite{ABCHT}.

\bigskip
\noindent\textit{Construction of the witness.}
Suppose $\Phi$ is irreducible. By Proposition~\ref{size}, $s$ is the number of exponents
greater than $h/2$. We construct the witness in Theorem~\ref{main} as follows
(Section~\ref{flags}).

Choose a leaf of $\Gamma$, that is, a vertex with exactly one neighbor. Record the leaf and
delete its neighbor together with all edges incident with that neighbor. The leaf remains
as an isolated vertex. Repeat in the remaining graph until there are no edges.

\Needspace{4.5\baselineskip}
Starting with $V$, intersect successively with the hyperplanes corresponding to
\begin{enumerate}\setlength{\itemsep}{0pt}
 \item[\upshape(1)] the recorded leaves in any order,
 \item[\upshape(2)] the other remaining vertices in any order,
 \item[\upshape(3)] the deleted vertices in reverse order of deletion.
\end{enumerate}
Theorem~\ref{restrictions}(i) applies in steps (1) and (2). The recorded leaves have
distinct partners among the deleted vertices, so each leaf increases the matching number by
one. These restrictions remove the $s$ exponents above $h/2$, largest first. The other
remaining vertices leave the matching number unchanged, so each removes one copy of $h/2$.

The reverse order in step (3) lets us use Theorem~\ref{restrictions}(ii). When $i$ vertices
are still to be added, they are precisely the first $i$ vertices deleted. The leaves
recorded with them are still isolated in the graph on the roots already used. The $i$
recorded pairs therefore give the matching required in (ii).

There is a useful way to see the symmetry of this construction.
If we take the leaves in the order in which we recorded them, the two
ends of the $i$th matched edge occur in positions $i$ and $\ell+1-i$.
They remove the complementary exponents $e_{\ell+1-i}$ and $e_i$,
whose sum is $h$.
The unmatched vertices account for all copies of $h/2$.

\begin{example}\label{d6}
We construct a simple-root witness in type $D_6$. In this example, $i$ denotes the simple
root $\alpha_i$ at vertex $i$ in the diagrams below. The exponents are $1,3,5,5,7,9$ and
$h=10$ \cite[\S3.7, Table~1]{Hum}.

Record the leaf $5$ and remove $4$. Now $3$ is a leaf with unique neighbor $2$, and $6$ is
isolated. Record $3$ and remove $2$. The remaining vertices are $1,3,5,6$, and there are no
edges. Taking $6,1$ in step (2) gives the order
\[
                     5,3,\quad 6,1,\quad 2,4 .
\]
Why take $3$ before $6$? Restriction to $H_{\alpha_5}$ removes the largest exponent $9$. The
next restriction must remove the exponent $7$. The thick edges show a maximum matching for
each choice.
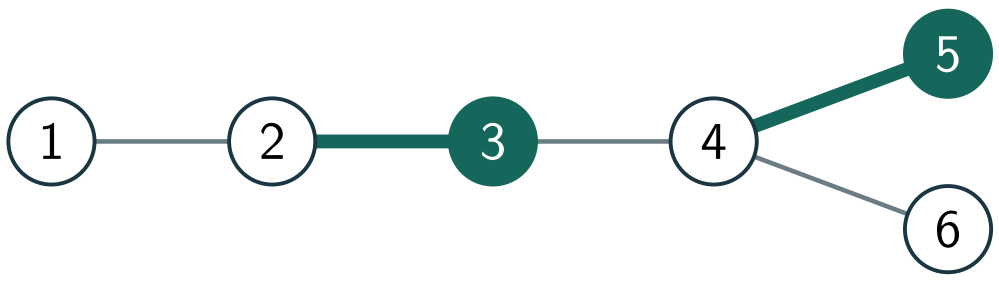
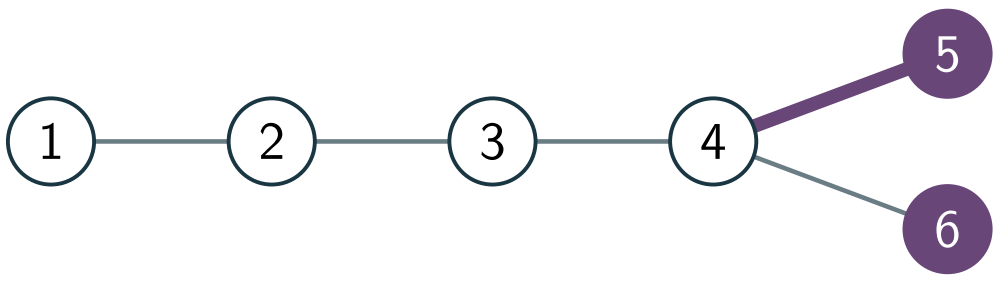
\begin{center}
\smallskip
\begin{tikzpicture}
\Dsixgraphs
\end{tikzpicture}
\par\smallskip
\end{center}
On the left $3$ and $5$ can be matched to $2$ and $4$, respectively. On the right each of
$5$ and $6$ can only be matched to $4$. Theorem~\ref{restrictions}(i) gives
\[
 \exp(\A^{X_{\{3,5\}}})=(1,3,5,5),\qquad
 \exp(\A^{X_{\{5,6\}}})=(1,3,5,7).
\]
Thus adjoining $3$ removes the exponent $7$, whereas
adjoining $6$ would remove one copy of $h/2=5$.

Starting with $5,3$, we next adjoin $6$ and $1$ in
either order. The matching number stays equal to two,
so each step removes one copy of $5$.

The resulting plane has exponents $1,3$. We may take the last two vertices $2$ and $4$ in
either order, since either choice gives a line with exponent $1$.
\end{example}

Here $s=2$. By Theorem~\ref{extension}(c) a witness for $\A$ can pass through $X_{\{3,5\}}$,
but none can pass through $X_{\{5,6\}}$. The restriction to $X_{\{5,6\}}$
is nevertheless flag-accurate. Adjoining $3,1,2,4$ in this order removes
$7,5,3,1$, respectively. Example~\ref{e8} shows why the order in step (3)
matters in type $E_8$.

\section{Preliminaries}\label{pre}

\subsection{Arrangements and root systems}\label{arrsys}
We use the notation of \cite[\S2.1]{ATT}. Let $\B$ be a central
arrangement in an $m$-dimensional real vector space $U$. Choose a
basis $\{x_1,\ldots,x_m\}$ of $U^*$ and put
$S:=\R[x_1,\ldots,x_m]$. For each $H\in\B$, choose
$\alpha_H\in U^*\setminus\{0\}$ such that $H=\ker\alpha_H$.

\Needspace{5\baselineskip}
An $\R$-linear map $\theta\colon S\to S$ is called a
\emph{derivation} if
$\theta(fg)=f\theta(g)+g\theta(f)$ for all $f,g\in S$.
Let $\operatorname{Der}(S)$ denote the set of derivations of $S$
over $\R$. Then $\operatorname{Der}(S)$ is a free $S$-module
with basis $\{\partial_1,\ldots,\partial_m\}$, where
$\partial_i:=\partial/\partial x_i$. The module of
\emph{logarithmic derivations} of $\B$ is defined by
\[
 D(\B):=\{\theta\in\operatorname{Der}(S)\mid
       \theta(\alpha_H)\in\alpha_H S\text{ for all }H\in\B\}.
\]

A nonzero derivation $\theta=\sum_{i=1}^m f_i\partial_i$ is
\emph{homogeneous of degree $d$} if each nonzero $f_i$ is
homogeneous of degree $d$. We then write $\deg\theta=d$.
The arrangement $\B$ is called \emph{free} if $D(\B)$ is a
free $S$-module. In this case, $D(\B)$ admits a homogeneous
basis $\{\theta_1,\ldots,\theta_m\}$ \cite[Prop.~4.18]{OT}.
The multiset
\[
             \exp(\B):=\{\deg\theta_1,\ldots,\deg\theta_m\}
\]
is independent of the choice of a homogeneous basis
\cite[Prop.~A.24]{OT}. Its members are called the
\emph{exponents} of $\B$.

For $Y\in L(\B)$, the \emph{localization} of $\B$ at $Y$ is
defined by
\[
          \B_Y:=\{H\in\B\mid Y\subseteq H\}.
\]
Put
\[
          I(Y):=\sum_{H\in\B_Y}\alpha_H S,
          \qquad \overline{S}:=S/I(Y).
\]
For $\theta\in D(\B)$, the \emph{restriction} of $\theta$ to
$Y$ is the derivation $\theta^Y\in\operatorname{Der}(\overline{S})$
defined by
\[
          \theta^Y(f+I(Y)):=\theta(f)+I(Y)
          \qquad(f\in S).
\]
Then $\theta^Y\in D(\B^Y)$ \cite[Lem.~2.12]{OST}.
Since $I(Y)$ is homogeneous, $\deg\theta^Y=\deg\theta$ whenever
$\theta$ is homogeneous and $\theta^Y\ne0$.

By Terao's factorization theorem \cite{Ter81},
\cite[Thm.~4.137]{OT}, if $\B$ is free with
$\exp(\B)=\{a_1,\ldots,a_m\}$, then
\[
             \chi(\B,t)=\prod_{i=1}^m(t-a_i),\qquad
             |\B|=\sum_{i=1}^m a_i .
\]

Throughout Sections~\ref{pre}--\ref{exponents} we assume that $\Phi$ is irreducible. For
$\alpha\in\Phi$ put $\widehat\alpha=\alpha/\|\alpha\|$ and
$\alpha^\vee=2\alpha/(\alpha,\alpha)$. The reflection in $H_\alpha$ is
$s_\alpha(x)=x-(x,\alpha^\vee)\alpha$ \cite[\S1.1]{Hum}. We recall from \cite[Ch.~V, \S6,
no.~2, (2), Thm.~1 and its corollary]{Bou} that $e_1=1$, $e_\ell=h-1$ and
\begin{equation}\label{basic}
 e_i+e_{\ell+1-i}=h,\qquad
 |\Phi^+|=\frac{\ell h}{2},\qquad
 \sum_{\beta\in\Phi^+}(x,\widehat\beta)^2=\frac h2\|x\|^2
 \quad(x\in V).
\end{equation}
We also use \eqref{basic} for irreducible subsystems, taking $x$ in their span.

For nonproportional roots $\alpha,\beta\in\Phi$ we have \cite[Ch.~VI, \S1,
no.~3, pp.~160--161]{Bou}
\begin{equation}\label{cartan}
  (\alpha,\beta^\vee)(\beta,\alpha^\vee)
       =4(\widehat\alpha,\widehat\beta)^2\in\{0,1,2,3\}.
\end{equation}

The Weyl arrangement $\A$ is free and its exponents are the exponents $e_1,\ldots,e_\ell$ of
$W$ \cite[Thm.~6.60]{OT}. For the proof using invariant polynomials see \cite[proof of
Thm.~4.6, Steps~1--2]{Sai} and \cite[Ch.~V, \S6, no.~2, Prop.~3]{Bou}.

For $X\in L(\A)$ let $\Delta_X$ be the base of $\Phi_X$ determined by
$\Phi_X^+=\Phi_X\cap\Phi^+$. Since $\Phi_X=\Phi\cap X^\perp$, any base of $\Phi_X$ extends
to a base of $\Phi$ \cite[Ch.~VI, \S1, no.~7, Prop.~24(i), p.~178]{Bou}. In particular,
$\Phi_X$ is a parabolic subsystem. If $X\subseteq X_P$, then $P\subseteq\Delta_X$.

\subsection{The Dynkin diagram and matchings}\label{roots}
Since $\Phi$ is irreducible, $\Gamma$ is a tree
\cite[Ch.~V, \S4, no.~8, Cor. to Prop.~8]{Bou}.
Recall that $b(I)=\nu(\Gamma_I)$ for every independent set
$I\subseteq\Delta$. If $I\subseteq J\subseteq\Delta$ and $J$ is
independent, then
\begin{equation}\label{mono}
               b(I)\le b(J)\le b(I)+|J\setminus I|.
\end{equation}

For a base $\Delta'$ of $\Phi$, let $\Gamma'$ denote its diagram.

\begin{lemma}\label{basechange}
Let $I,J\subseteq\Delta$ be independent sets in $\Gamma$. If $wI=J$ for some $w\in W$, then
$b_\Gamma(I)=b_\Gamma(J)$. In particular, if $\Delta'$ is another base containing $I$, then
$b_{\Gamma'}(I)=b_\Gamma(I)$.
\end{lemma}
\begin{proof}
Suppose that $wI=J$ for some $w\in W$. By the Howlett--Deodhar
theorem \cite[Prop.~3.2]{Ric}, there is a sequence of elementary
equivalences from $I$ to $J$. By \cite[Lem.~3.1]{Ric}, every
intermediate set is independent. Thus it suffices to prove the
assertion when $I$ and $J$ are distinct and elementarily equivalent.

By the definition of elementary equivalence \cite[p.~9]{Ric},
we may write
\[
          I=T\cup\{\alpha\},\qquad J=T\cup\{\delta\},
\]
where $\alpha$ and $\delta$ belong to the same connected component
of $\Gamma[T\cup\{\alpha,\delta\}]$. Since $I$ and $J$ are
independent, neither $\alpha$ nor $\delta$ has a neighbor in $T$.
Hence $\alpha$ and $\delta$ are adjacent.

A maximum matching in $\Gamma_T$ covers neither $\alpha$ nor
$\delta$. Adding the edge $\{\alpha,\delta\}$ gives a matching of
size $b(T)+1$ in both $\Gamma_I$ and $\Gamma_J$. Thus
\eqref{mono} gives
\[
               b(I)=b(T)+1=b(J).
\]

For the second assertion, choose $u\in W$ such that
$u\Delta'=\Delta$ \cite[\S1.4]{Hum}. Since $u$ induces an
isomorphism from $\Gamma'$ to $\Gamma$, we have
$b_{\Gamma'}(I)=b_\Gamma(uI)$. By the first assertion,
$b_\Gamma(uI)=b_\Gamma(I)$, as desired.
\end{proof}

Let $P,Q\subseteq\Delta$ be independent sets. By
\cite[Lems.~(3.4) and (3.5)]{OS}
(see also \cite[Lem.~2.19]{ATT}), $X_P$ and $X_Q$ lie in the
same $W$-orbit if and only if $P$ and $Q$ lie in the same
$W$-orbit.
In this case, $b(P)=b(Q)$ by Lemma~\ref{basechange}.

We shall also use the following fact about matchings in a forest.

\begin{lemma}\label{forest}
Let $A$ and $B$ be disjoint nonempty sets of vertices of a forest. Suppose a matching pairs
$A$ bijectively with $B$. Then some vertex of $A$ has its partner as its only neighbor in
$B$. The same assertion holds with $A$ and $B$ interchanged.
\end{lemma}
\begin{proof}
Put $m=|A|=|B|$. If every vertex of $A$ had at least two neighbors in $B$, there would be
at least $2m$ edges between $A$ and $B$. This is impossible since a forest on $2m$ vertices
has at most $2m-1$ edges. Every vertex of $A$ has its partner in $B$, so some vertex has
exactly that one neighbor in $B$. The argument is symmetric.
\end{proof}

\subsection{The matching number and the exponents}\label{matching}
Choose a bipartition $\Delta=\Delta_1\sqcup\Delta_2$ of the tree
$\Gamma$. Put
\[
 u=\prod_{\alpha\in\Delta_1}s_\alpha,\qquad
 v=\prod_{\alpha\in\Delta_2}s_\alpha,\qquad c=uv .
\]
The reflections in each product commute, and $c$ is a Coxeter element.

\begin{proposition}\label{size}
We have
\[
 s=\nu(\Gamma)=\#\{i\mid e_i<h/2\}=\#\{i\mid e_i>h/2\}.
\]
The multiplicity of $h/2$ among the exponents is $\ell-2s$.
For every independent set $I\subseteq\Delta$,
\begin{equation}\label{null}
 b(I)\le s,\qquad
 |I|-b(I)=\dim\bigl(X_I^\perp\cap\ker(1+c)\bigr)\le\ell-2s.
\end{equation}
\end{proposition}

\begin{proof}
For $\alpha\in\Delta_1$
we have $u\alpha=-\alpha$ and
$v\alpha=\alpha-\sum_{\beta\in\Delta_2}(\alpha,\beta^\vee)\beta$.
Interchanging the two parts gives, for every $\alpha\in\Delta$,
\[
        (u+v)\alpha=-\sum_{\beta\in\Delta\setminus\{\alpha\}}
                                  (\alpha,\beta^\vee)\beta .
\]
Thus the matrix of $u+v$ in the base $\Delta$ has zero diagonal,
and its nonzero entries correspond exactly to the edges of $\Gamma$.
The rank formula for forests \cite[Cor.~2.9]{JP} gives
$\rk(u+v)=2\nu(\Gamma)$.

Since $u^2=1$, we have $u+v=u(1+c)$. Hence the kernel of $u+v$
is the $(-1)$-eigenspace of $c$. The element $c$ has finite order
and is diagonalizable over $\mathbb C$. Its eigenvalues
are $\exp(2\pi\mathrm i e_j/h)$ for $1\le j\le\ell$
\cite[Ch.~V, \S6, no.~2, Def.~2]{Bou}. It follows that
\[
 \ell-2\nu(\Gamma)=\dim\ker(u+v)=\#\{j\mid e_j=h/2\}.
\]
The symmetry $e_j+e_{\ell+1-j}=h$ proves the first assertion.

We have $b(I)\le s$ since $\Gamma_I\subseteq\Gamma$. To prove
the rest of \eqref{null}, restrict $u+v$ to $X_I^\perp=\Span_\R I$.
Since $I$ is independent, the image lies in $\Span_\R(\Delta\setminus I)$.
Let $A$ be the matrix of this map with respect to the bases $I$
and $\Delta\setminus I$. The nonzero entries of $A$ correspond
to the edges of $\Gamma_I$. Applying the rank formula to the
forest $\Gamma_I$ gives
\[
 2\rk A
 =\rk\begin{pmatrix}0&A^{\mathsf t}\\ A&0\end{pmatrix}
 =2\nu(\Gamma_I)=2b(I).
\]
The kernel of the restricted map is $X_I^\perp\cap\ker(1+c)$.
Its dimension is therefore $|I|-b(I)$, as claimed.
\end{proof}

For simply laced $\Phi$, the equality
$\nu(\Gamma)=\#\{i\mid e_i<h/2\}$ also appears in
\cite[proof of Prop.~1.3]{Ciu}.

\section{Cardinalities of restrictions}\label{local}

\subsection{Comparing two restrictions}

Let $X\in L(\A)$ and $Y\in\A^X$. Extend a base of $\Phi_X$ to a base of $\Phi_Y$. We add
just one root, since $Y$ has codimension one in $X$. The component of $\Phi_Y$ containing
this root is the unique component not contained in $\Phi_X$. We denote it by $\Psi_X(Y)$ and
write $h_X(Y)$ for its Coxeter number. This is the relative Coxeter number $h(X,Y)$ of
Bernardi and Douvropoulos \cite[p.~3]{BD}. In particular, if $X=X_P$, then
$\Delta_Y=P\cup\{\gamma\}$ and $\Psi_X(Y)$ is the component containing $\gamma$.

We shall use the following partition, as in \cite[Lem.~3.9(iii)]{ATT}. Each
$\beta\in\Phi^+\setminus\Phi_X^+$ defines a hyperplane $X\cap H_\beta$ of $X$. For
$Y\in\A^X$ we have $\beta\in\Phi_Y$ if and only if $Y\subseteq H_\beta$. Since $Y$ and
$X\cap H_\beta$ are both hyperplanes of $X$, this is equivalent to $Y=X\cap H_\beta$. Hence
\begin{equation}\label{partition}
 \Phi^+\setminus\Phi_X^+
 =\bigsqcup_{Y\in\A^X}\bigl(\Phi_Y^+\setminus\Phi_X^+\bigr).
\end{equation}

For $\dim X>0$ the next identity follows by comparing the coefficients
of $t^{\dim X-1}$ in \cite[Prop.~4.6]{DJV} for the interval from
$\{0\}$ to $X$. For each $Y\in\A^X$, all components of $\Phi_Y$
other than $\Psi_X(Y)$ lie in $X^\perp$. Thus the span of $\Psi_X(Y)$
meets $X$ in the line $X\cap Y^\perp$, so $h_X(Y)$ occurs once
\cite[Notation~4.5]{DJV}. We give a direct proof.

\begin{lemma}\label{sum}
For $X\in L(\A)$ we have
\[
 \sum_{Y\in\A^X} h_X(Y)=h\dim X .
\]
\end{lemma}
\begin{proof}
Let $p_X$ be the orthogonal projection onto $X$. Summing \eqref{basic}
over an orthonormal basis of $X$ gives
\[
          \sum_{\beta\in\Phi^+}\|p_X\widehat\beta\|^2
                          =\frac{h}{2}\dim X .
\]

\Needspace{7\baselineskip}
The roots in $\Phi_X$ contribute zero. For $Y\in\A^X$ choose a unit
vector $n$ in $X\cap Y^\perp$. If $\beta\in\Phi_Y$, then
$p_X\widehat\beta=(n,\widehat\beta)n$. Since all components of
$\Phi_Y$ other than $\Psi_X(Y)$ lie in $X^\perp$ and
$n\in Y^\perp=\Span_\R\Phi_Y$, we have $n\in\Span_\R\Psi_X(Y)$.
Thus another application of \eqref{basic} gives
\[
 \sum_{\beta\in\Phi_Y^+\setminus\Phi_X^+}\|p_X\widehat\beta\|^2
 =\sum_{\beta\in\Psi_X(Y)^+}(n,\widehat\beta)^2
 =\frac{h_X(Y)}2.
\]
Now sum over $Y$ and use \eqref{partition}.
\end{proof}

The identity also follows by comparing degrees in \cite[Thm.~2.5 and Prop.~2.9]{AFS}.
Indeed, for $Y=X\cap H_\beta$, their subsystem $R_{X,\beta}$ is
$\Phi\cap(X^\perp+\R\beta)=\Phi_Y$, and its component containing $\beta$ is $\Psi_X(Y)$.

We now compare the two restrictions to $X_P$ and $X_S$ when every vertex of $S$ is isolated
in $\Gamma[P]$. The case $|P|=2$, $|S|=1$ is \cite[Prop.~3.13]{ATT}. In higher codimension
the subsystems $\Phi_Y$ have rank $|P|+1$, as noted in \cite[Rem.~3.15]{ATT}. The next
formula uses only the component $\Psi_X(Y)$ of each such subsystem.

\begin{proposition}\label{comparison}
Let $S\subseteq P\subseteq\Delta$, where every member of $S$ is isolated in $\Gamma[P]$. Put
$X=X_P$ and $U=X_S$. Then
\begin{equation}\label{comparison-eq}
 |\A^U|-|\A^X|
 =\frac{h}{2}(\dim U-\dim X)
 +\sum_{\substack{Y\in\A^X\\ \Psi_X(Y)\cap S=\varnothing}}
         \left(\frac{h_X(Y)}2-1\right).
\end{equation}
\end{proposition}
\begin{proof}
Since $S$ is a mutually orthogonal base of $\Phi_U$, we have $\Phi_U=\bigsqcup_{\delta\in
S}\{\pm\delta\}$. Each $\{\pm\delta\}$ is also a component of $\Phi_X$, since $\delta$ is
isolated in $\Gamma[P]$.

By Lemma~\ref{sum},
\begin{equation}\label{count1}
 \frac{h}{2}\dim X-|\A^X|=\sum_{Y\in\A^X}\left(\frac{h_X(Y)}2-1\right),
\end{equation}
and we have the same identity for $U$. We compare the two right-hand sides by grouping the
hyperplanes $K$ of $\A^U$ according to their intersection with $X$.

For $K\in\A^U$ write $\Delta_K=S\cup\{\eta_K\}$. Then $K=U\cap H_{\eta_K}$, so $K\cap
X=X\cap H_{\eta_K}$ because $X\subseteq U$. First suppose $X\subseteq K$. Then
$\eta_K\in\Phi_X\setminus\Phi_U$. Since each $\{\pm\delta\}$ with $\delta\in S$ is a
component of $\Phi_X$, we have $\eta_K\perp S$. Hence $\Psi_U(K)=\{\pm\eta_K\}$, $h_U(K)=2$
and the term for $K$ is zero.

Every other $K$ meets $X$ in a hyperplane of $\A^X$. Fix $Y\in\A^X$ and put $\mathcal
K_Y=\{K\in\A^U\mid K\cap X=Y\}$ and $\Psi=\Psi_X(Y)$. We claim that
\begin{equation}\label{oneY}
 \sum_{K\in\mathcal K_Y}\left(\frac{h_U(K)}2-1\right)
 =
 \begin{cases}
  0 &\text{if }S\cap\Psi=\varnothing,\\
  h_X(Y)/2-1 &\text{if }S\cap\Psi\ne\varnothing .
 \end{cases}
\end{equation}
For $K\in\mathcal K_Y$ we have $\eta_K\in\Phi_Y\setminus\Phi_X$ since $Y=X\cap H_{\eta_K}$.
In particular, $\eta_K\in\Psi$. If $S\cap\Psi=\varnothing$, then $\eta_K$ is orthogonal to
$S$, so every term on the left of \eqref{oneY} vanishes.

Suppose $S\cap\Psi\ne\varnothing$. To compare the two sides we need one root that belongs to
every component contributing a nonzero term. In fact we have
\[
     S\cap\Psi\subseteq\Psi_U(K)
       \qquad(K\in\mathcal K_Y,\ h_U(K)>2).
\]
To see this, write $\Delta_Y=P\cup\{\gamma\}$. In the base $\Delta_Y\cap\Psi$ of $\Psi$,
every vertex of $S\cap\Psi$ is adjacent to $\gamma$. Indeed, it has no neighbor in $P$, and
it must have a neighbor since the diagram of $\Psi$ is connected and contains $\gamma$.
Thus all edges meeting $S\cap\Psi$ share the endpoint $\gamma$. The matching number of
$S\cap\Psi$ in this diagram is one.

Fix $K\in\mathcal K_Y$ with $h_U(K)>2$. Since $Y\subseteq K$, extend
$\Delta_K=S\cup\{\eta_K\}$ to a base $\Delta'$ of $\Phi_Y$. Both $\Delta_Y\cap\Psi$ and
$\Delta'\cap\Psi$ are bases of $\Psi$ containing $S\cap\Psi$. By Lemma~\ref{basechange} the
matching number in the second base is also one.

The component $\Psi_U(K)$ containing $\eta_K$ has rank at least two. Thus $\eta_K$ has a
neighbor $\delta$ in $S$, necessarily in $S\cap\Psi$. Let $\delta'$ be any other vertex of
$S\cap\Psi$. It has a neighbor in $\Delta'\cap\Psi$ by connectedness. This neighbor cannot
be $\delta$, since $S$ is independent. If it were different from $\eta_K$ as well, its edge
with $\delta'$ and the edge $\{\delta,\eta_K\}$ would form a matching of size two. Thus
every member of $S\cap\Psi$ is adjacent to $\eta_K$ and belongs to $\Psi_U(K)$. This proves
the inclusion.

Fix $\alpha\in S\cap\Psi$. We can now use the same root $\alpha$ to evaluate all the terms
in \eqref{oneY}. By \eqref{partition},
\[
 \Phi_Y^+\setminus\Phi_X^+
   =\bigsqcup_{K\in\mathcal K_Y}\bigl(\Phi_K^+\setminus\Phi_U^+\bigr).
\]
Indeed, let $\beta$ belong to the left-hand side. By \eqref{partition}, $X\cap H_\beta=Y$.
Since $\Phi_U\subseteq\Phi_X$, the root $\beta$ defines a hyperplane $K=U\cap H_\beta$ of
$\A^U$. We have $K\cap X=Y$, so $K\in\mathcal K_Y$. Conversely, if
$\beta\in\Phi_K^+\setminus\Phi_U^+$ for $K\in\mathcal K_Y$, then $X\cap H_\beta=X\cap K=Y$.
The union is disjoint because $\beta$ determines $K$.

Since $\{\pm\alpha\}$ is a component of $\Phi_X$, the only positive root of $\Phi_X$
nonorthogonal to $\alpha$ is $\alpha$ itself. Applying \eqref{basic} in $\Psi$ gives
\[
 \sum_{\beta\in\Phi_Y^+\setminus\Phi_X^+}(\widehat\alpha,\widehat\beta)^2
   =\frac{h_X(Y)}2-1 .
\]
For $K\in\mathcal K_Y$ with $h_U(K)>2$, we have $\alpha\in\Psi_U(K)$ by the inclusion just
proved. Since $\{\pm\alpha\}$ is also a component of $\Phi_U$, the same calculation gives
\[
 \sum_{\beta\in\Phi_K^+\setminus\Phi_U^+}(\widehat\alpha,\widehat\beta)^2
   =\frac{h_U(K)}2-1 .
\]
If $h_U(K)=2$, both sides vanish since $\Phi_K^+\setminus\Phi_U^+=\{\eta_K\}$ and
$\eta_K\perp\alpha$. Summing over $K\in\mathcal K_Y$ and using the disjoint union proves
\eqref{oneY}.

Finally, subtract \eqref{count1} for $U$ from \eqref{count1} for $X$. By \eqref{oneY}, the
terms for which $\Psi_X(Y)$ meets $S$ cancel, giving \eqref{comparison-eq}.
\end{proof}

\begin{corollary}\label{drop}
Let $I\subseteq P\subseteq\Delta$, where $P$ is mutually orthogonal. If $b(I)=b(P)$, then
\[
              |\A^{X_I}|-|\A^{X_P}|=(|P|-|I|)\frac h2 .
\]
\end{corollary}
\begin{proof}
Apply Proposition~\ref{comparison} with $S=I$ and $X=X_P$. It suffices to show that the sum
in \eqref{comparison-eq} vanishes. Suppose that $Y$ contributes a nonzero term and write
$\Delta_Y=P\cup\{\gamma\}$. The component containing $\gamma$ is disjoint from $I$ and has
rank at least two. Thus $\gamma$ is orthogonal to $I$ and adjacent to some $\alpha\in
P\setminus I$.

Extend $\Delta_Y$ to a base of $\Phi$. By Lemma~\ref{basechange} we may compute both
matching numbers in this base. Since $P$ is mutually orthogonal, a maximum matching from $I$
pairs its matched vertices with vertices outside $P$. It does not use $\gamma$, which is
orthogonal to $I$. Adding $\{\alpha,\gamma\}$ therefore gives a matching from $P$ of size
$b(I)+1$, contrary to $b(I)=b(P)$.
\end{proof}

\subsection{Adjoining an orthogonal simple root}

Let $T\subseteq\Delta$ consist of mutually orthogonal roots and let
$\alpha\in\Delta\setminus T$ be orthogonal to $T$. Put
$X=X_{T\cup\{\alpha\}}$. Then
\[
 \Phi_{X_T}=\bigsqcup_{\delta\in T}\{\pm\delta\},
 \qquad
 \Phi_X=\Phi_{X_T}\sqcup\{\pm\alpha\}.
\]
For each $Y\in\A^X$, write
$\Delta_Y=T\cup\{\alpha,\gamma\}$.
If $\Psi_X(Y)\cap T=\varnothing$, then the base of $\Psi_X(Y)$
is either $\{\gamma\}$ or $\{\alpha,\gamma\}$. In the former
case $h_X(Y)=2$. Thus Proposition~\ref{comparison}, applied
with $S=T$ and $P=T\cup\{\alpha\}$, gives
\begin{equation}\label{step}
 |\A^{X_T}|-|\A^X|
 =\frac h2+
 \sum_{\substack{Y\in\A^X,\ \Psi_X(Y)\cap T=\varnothing\\
                  \rk\Psi_X(Y)=2}}
 \left(\frac{h_X(Y)}2-1\right).
\end{equation}

To evaluate the sum in \eqref{step}, we associate to any set $T$
of mutually orthogonal simple roots the set
\[
 \Omega_T=
 \{\beta\in\Phi\setminus\Phi_{X_T}\mid
 \Phi\cap\Span_\R(T\cup\{\beta\})
 =\Phi_{X_T}\sqcup\{\pm\beta\}\}.
\]
In particular, $\alpha\in\Omega_T$.
Since $(X_T\cap H_\beta)^\perp=\Span_\R(T\cup\{\beta\})$,
it follows from \eqref{partition} that $\beta\in\Omega_T$
if and only if $H_\beta$ is the unique hyperplane of $\A$
whose restriction to $X_T$ is $X_T\cap H_\beta\in\A^{X_T}$.

We show that $\Omega_T$ is a root system in its span.
Let $\beta\in\Omega_T$ and $\delta\in T$. Since
\[
 s_\delta(\beta)=\beta-(\beta,\delta^\vee)\delta
 \in\Phi\cap\Span_\R(T\cup\{\beta\})
\]
and $s_\delta(\beta)\notin\Span_\R T$, we have
$s_\delta(\beta)=\pm\beta$. Comparing the coefficients of
$\beta$ gives $s_\delta(\beta)=\beta$. Hence $\beta\perp T$.
In particular, $s_\beta$ fixes $T$ pointwise. Applying
$s_\beta$ to the defining equality for any $\xi\in\Omega_T$
gives
\[
 \Phi\cap\Span_\R(T\cup\{s_\beta(\xi)\})
 =\Phi_{X_T}\sqcup\{\pm s_\beta(\xi)\}.
\]
Thus $s_\beta(\xi)\in\Omega_T$. The remaining axioms follow
from those for $\Phi$. Put $\Omega_T^+=\Omega_T\cap\Phi^+$.

When $T=\{\delta\}$, the roots in $\Omega_T$ are precisely
those $\beta$ for which $\{\delta,\beta\}$ is an $A_1^2$ set
in the sense of \cite[Def.~3.1]{ATT}. In general,
$\Omega_{\{\delta\}}\subseteq\Phi\cap\delta^\perp$, with
equality if $\Phi$ is simply laced
\cite[proof of Cor.~4.35]{ATT}.
The inclusion can be strict. For example, in type $B_2$,
the roots $\delta=\varepsilon_1-\varepsilon_2$ and $\beta=\varepsilon_1+\varepsilon_2$ are
orthogonal, but $\beta\notin\Omega_{\{\delta\}}$ since
$\varepsilon_1=(\delta+\beta)/2$ is also a root.

\begin{proposition}\label{step2}
Let $\Omega$ be the irreducible component of $\Omega_T$
containing $\alpha$. Then
\[
 |\A^{X_T}|-|\A^{X_{T\cup\{\alpha\}}}|
 =\frac{h+h(\Omega)}2-1,
\]
where $h(\Omega)$ is the Coxeter number of $\Omega$.
In particular, taking $T=\varnothing$, we recover
$|\A|-|\A^{H_\alpha}|=h-1$ \cite[Thm.~3.7]{OST}.
\end{proposition}

\begin{proof}
We show that the sum in \eqref{step} is equal to
\begin{equation}\label{omega}
 \sum_{\beta\in\Omega_T^+\setminus\{\alpha\}}
       (\widehat\alpha,\widehat\beta)^2.
\end{equation}

Let $Y$ occur in the sum in \eqref{step}. Then
$\Psi_X(Y)$ has base $\{\alpha,\gamma\}$ and
\[
 \Phi_Y=\Phi_{X_T}\sqcup\Psi_X(Y)
\]
is an orthogonal decomposition. Hence, for every
$\beta\in\Psi_X(Y)$, we have
\[
 \Phi\cap\Span_\R(T\cup\{\beta\})
 =\Phi_Y\cap\Span_\R(T\cup\{\beta\})
 =\Phi_{X_T}\sqcup\{\pm\beta\}.
\]
Thus $\Psi_X(Y)\subseteq\Omega_T$. By \eqref{basic},
\[
 \frac{h_X(Y)}2-1
 =\sum_{\beta\in\Psi_X(Y)^+\setminus\{\alpha\}}
       (\widehat\alpha,\widehat\beta)^2.
\]
The sets $\Psi_X(Y)^+\setminus\{\alpha\}$ are disjoint
for distinct $Y$, since each such $\beta$ determines
$Y=X\cap H_\beta$ by \eqref{partition}.

It remains to show that every nonzero term in \eqref{omega}
occurs in one of these sums. Let
$\beta\in\Omega_T^+\setminus\{\alpha\}$ with
$(\alpha,\beta)\ne0$. Since
$\beta\notin\Phi_X=\Phi_{X_T}\sqcup\{\pm\alpha\}$, we may put
\[
 Y=X\cap H_\beta\in\A^X
 \qquad\text{and write}\qquad
 \Delta_Y=T\cup\{\alpha,\gamma\}.
\]

\medskip
\noindent
\emph{Claim.} We have $\gamma\perp T$.

\medskip
\noindent
Write
\begin{equation}\label{beta-expansion}
 \beta=\sum_{\eta\in T}k_\eta\eta
       +k_\alpha\alpha+k_\gamma\gamma
\end{equation}
in the base $\Delta_Y$ of $\Phi_Y$.
We first show that $k_\gamma$ is odd.

Since $\beta\in\Omega_T$ and $\beta\perp T$, the set
$T\cup\{\beta\}$ is a base of the parabolic subsystem
\[
 \Phi_Y\cap\Span_\R(T\cup\{\beta\})
 =\Phi_{X_T}\sqcup\{\pm\beta\}.
\]
Extend $T\cup\{\beta\}$ to a base
$\Delta'_Y=T\cup\{\beta,\gamma'\}$ of $\Phi_Y$.

Suppose that $k_\gamma$ is even. Then $k_\alpha$ must be
odd. Indeed, if both were even, the coefficient of $\beta$
on the right-hand side of \eqref{beta-expansion}, when
expressed in the base $\Delta'_Y$, would be even, whereas
that on the left-hand side is $1$.

Taking inner products in \eqref{beta-expansion} with
$\alpha^\vee$ and $\beta^\vee$, respectively, and using
$\alpha,\beta\perp T$, we obtain
\[
 \begin{aligned}
 (\beta,\alpha^\vee)
   &=2k_\alpha+k_\gamma(\gamma,\alpha^\vee),\\
 2&=k_\alpha(\alpha,\beta^\vee)
      +k_\gamma(\gamma,\beta^\vee).
 \end{aligned}
\]
The first equality implies that $(\beta,\alpha^\vee)$
is even. Since $k_\alpha$ is odd, the second implies
that $(\alpha,\beta^\vee)$ is also even.
This contradicts \eqref{cartan}, since $\alpha$ and
$\beta$ are nonorthogonal and nonproportional.
Hence $k_\gamma$ is odd.

Next consider the dual root system $\Phi_Y^\vee$ with base
$\Delta_Y^\vee=T^\vee\cup\{\alpha^\vee,\gamma^\vee\}$,
where $T^\vee=\{\eta^\vee\mid\eta\in T\}$
\cite[Ch.~VI, \S1, no.~10, p.~180]{Bou}. Write
\[
 \beta^\vee=\sum_{\eta\in T}k_\eta^\vee\eta^\vee
       +k_\alpha^\vee\alpha^\vee
       +k_\gamma^\vee\gamma^\vee.
\]
Applying the same argument to $\Phi_Y^\vee$ with the bases
$\Delta_Y^\vee$ and $(\Delta'_Y)^\vee$, we conclude that
$k_\gamma^\vee$ is also odd.

Now let $\delta\in T$. Since $\beta\perp T$, the
expansions of $\beta$ and $\beta^\vee$ give
\[
 \begin{aligned}
 0=(\beta,\delta^\vee)
   &=2k_\delta+k_\gamma(\gamma,\delta^\vee),\\
 0=(\delta,\beta^\vee)
   &=2k_\delta^\vee+k_\gamma^\vee(\delta,\gamma^\vee).
 \end{aligned}
\]
Since $k_\gamma$ and $k_\gamma^\vee$ are odd,
both $(\gamma,\delta^\vee)$ and $(\delta,\gamma^\vee)$
are even. By \eqref{cartan}, they must vanish.
This proves the claim.

\medskip

It follows that each member of $T$ is isolated in the
Dynkin diagram of $\Delta_Y$. In particular,
$\Psi_X(Y)\cap T=\varnothing$.
Since $\beta\in\Phi_Y\setminus\Phi_X$, we have
$\beta\in\Psi_X(Y)$. Moreover, $(\alpha,\beta)\ne0$
implies that $\alpha\in\Psi_X(Y)$. Thus $\Psi_X(Y)$
has base $\{\alpha,\gamma\}$ and rank two.
Hence $Y$ occurs in the sum in \eqref{step} and $\beta$
contributes to the summand corresponding to $Y$.

This proves that the sum in \eqref{step} is equal to
\eqref{omega}. Since every root of $\Omega_T$ outside
$\Omega$ is orthogonal to $\alpha$, we obtain by
\eqref{basic}
\[
 \sum_{\beta\in\Omega_T^+\setminus\{\alpha\}}
       (\widehat\alpha,\widehat\beta)^2
 =
 \sum_{\beta\in\Omega^+\setminus\{\alpha\}}
       (\widehat\alpha,\widehat\beta)^2
 =\frac{h(\Omega)}2-1.
\]
The assertion follows from \eqref{step}.
\end{proof}

\begin{corollary}\label{slide}
Let $\alpha,\beta\in\Delta\setminus T$ be adjacent in
$\Gamma$ and orthogonal to $T$. Then
\[
 |\A^{X_{T\cup\{\alpha\}}}|
 =|\A^{X_{T\cup\{\beta\}}}|.
\]
\end{corollary}

\begin{proof}
Both $\alpha$ and $\beta$ belong to $\Omega_T$.
Since $(\alpha,\beta)\ne0$, they lie in the same
irreducible component of $\Omega_T$.
The assertion follows from Proposition~\ref{step2}.
\end{proof}

\section{The exponents of the restrictions}\label{exponents}

\subsection{The number of hyperplanes}
We first treat the case $b(P)=q$ in Theorem~\ref{restrictions}(i). Following \cite[Thm.~4.30
and proof of Thm.~4.28]{ATT}, we find one flat with the required number of hyperplanes and
then compare it with the others. Recall that $s=\nu(\Gamma)$.

For a root $\alpha$ of a root system $\Psi$, write
$\htroot_\Psi(\alpha)$ for the sum of its coefficients in the base
determined by $\Psi^+$. Put $\Phi_t=\{\alpha\in\Phi^+\mid
\htroot_\Phi(\alpha)=t\}$ for $t\ge1$.

\begin{lemma}\label{existence}
For $1\le q\le s$ there exists a set $P\subseteq\Delta$ of $q$ mutually orthogonal roots such that
\[
                    |\A^{X_P}|=e_1+\cdots+e_{\ell-q}.
\]
\end{lemma}
\begin{proof}
The dual partition formula of Shapiro, Steinberg, Kostant and Macdonald \cite[Cor.~1.2]{ABCHT} gives
\begin{equation}\label{height}
 |\Phi_t|=\#\{i\mid e_i\ge t\}.
\end{equation}
In particular, the largest height is $e_\ell=h-1$.

Let $t=e_{\ell-q+1}$ be the $q$th largest exponent, counted with multiplicity. Since $q\le
s=\#\{i\mid e_i>h/2\}$ by Proposition~\ref{size}, we have $t>h/2$. The last $q$ exponents
are at least $t$, and only the last $q-1$ can exceed $t$. Hence \eqref{height} gives
\[
   |\Phi_{t+1}|=\#\{i\mid e_i>t\}<q
       \le\#\{i\mid e_i\ge t\}=|\Phi_t|.
\]
Thus M\"ucksch and R\"ohrle \cite[Thm.~4.3]{MR} give $q$ roots in $\Phi_t$ whose hyperplanes
intersect in a flat with free restriction and exponents $e_1,\ldots,e_{\ell-q}$.

These roots are mutually orthogonal. Indeed, the difference of two distinct roots of height
$t$ has height zero and their sum has height $2t>h-1$. Neither is a root. Hence the roots
are orthogonal by \cite[Ch.~VI, \S1, no.~3, Thm.~1]{Bou}. Compare \cite[Lem.~4.29]{ATT}.

Let $\Psi$ be the root subsystem consisting of all roots in the
span of the chosen roots, with $\Psi^+=\Psi\cap\Phi^+$. The chosen
roots are mutually orthogonal, so $\Psi$ has rank $q$. They form an
antichain in $\Psi^+$, since every positive root of $\Psi$ has positive
height in $\Phi$ whereas the difference of two chosen roots has height
zero. Thus they form the base of $\Psi$ by Panyushev
\cite[Prop.~2.10(ii)]{Pan}, applied to each component.
Compare \cite[proof of Prop.~4.7]{ABCHT}.
Extend this base to a base of $\Phi$ and carry it to $\Delta$ by an element of $W$. The
images of the $q$ roots form a set $P$ as required, since $W$ preserves $\A$ and the number
of hyperplanes in a free arrangement is the sum of its exponents.
\end{proof}

\begin{lemma}\label{matched}
If $I\subseteq\Delta$ consists of $q$ mutually orthogonal roots and $b(I)=q$, then
\[
             |\A^{X_I}|=e_1+\cdots+e_{\ell-q}.
\]
\end{lemma}
\begin{proof}
We induct on $q$. The assertion for $q=0$ follows from \eqref{basic}. Suppose $q\ge1$ and note that $q=b(I)\le s$. Choose $P$ as in Lemma~\ref{existence}.

We first show that $b(P)=q$. Suppose $a=b(P)<q$. A maximum matching in $\Gamma_P$ covers a
subset $J$ of $P$ with $b(J)=|J|=a$. Apply Corollary~\ref{drop} to $J\subseteq P$, induction
to $J$ and Lemma~\ref{existence} to $P$. We get
\[
 (q-a)\frac h2
    =|\A^{X_J}|-|\A^{X_P}|
    =\sum_{i=1}^{\ell-a}e_i-\sum_{i=1}^{\ell-q}e_i
    =\sum_{i=\ell-q+1}^{\ell-a}e_i .
\]
As in Lemma~\ref{existence}, $q\le s$ implies $e_{\ell-q+1}>h/2$. Thus each of the $q-a$
terms in the last sum exceeds $h/2$, a contradiction. Hence $b(P)=q$.

We next show that $|\A^{X_P}|=|\A^{X_I}|$. Place indistinguishable tokens on the vertices of
an independent set, one per vertex. A \emph{slide} moves a token to a neighboring vertex so
that the occupied vertices remain independent. The token on a vertex is \emph{movable} if
some sequence of slides leaves that vertex unoccupied.

By Demaine et al.~\cite[Lem.~6]{tree}, two independent sets of the
same size in a tree can be transformed into each other by slides if all tokens in each set
are movable. Since each slide preserves the number of hyperplanes by Corollary~\ref{slide},
it suffices to verify movability for $I$ and $P$.

Since $b(I)=|I|$, there exists a matching in $\Gamma_I$
covering $I$. For each $\delta\in I$, denote its partner
in this matching by $f(\delta)\in\Delta\setminus I$. Let $\Delta=\Delta_1\sqcup\Delta_2$ be a bipartition
of $\Gamma$ and put $I_j=I\cap\Delta_j$ for $j=1,2$. We first move the tokens on $I_1$ to
their matched neighbors, keeping those on $I_2$ fixed.

Let $D\subseteq I_1$ consist of the vertices whose tokens have yet to move. Initially
$D=I_1$. At each stage the occupied vertices are
\[
          \underbrace{D}_{\text{still to move}}\ \sqcup\
          \underbrace{f(I_1\setminus D)}_{\text{already moved}}\ \sqcup\
          \underbrace{I_2}_{\text{fixed}} .
\]
In particular, all occupied vertices outside $D$ lie in $\Delta_2$, and all vertices of
$f(D)$ are vacant. See Figure~\ref{tokens}.

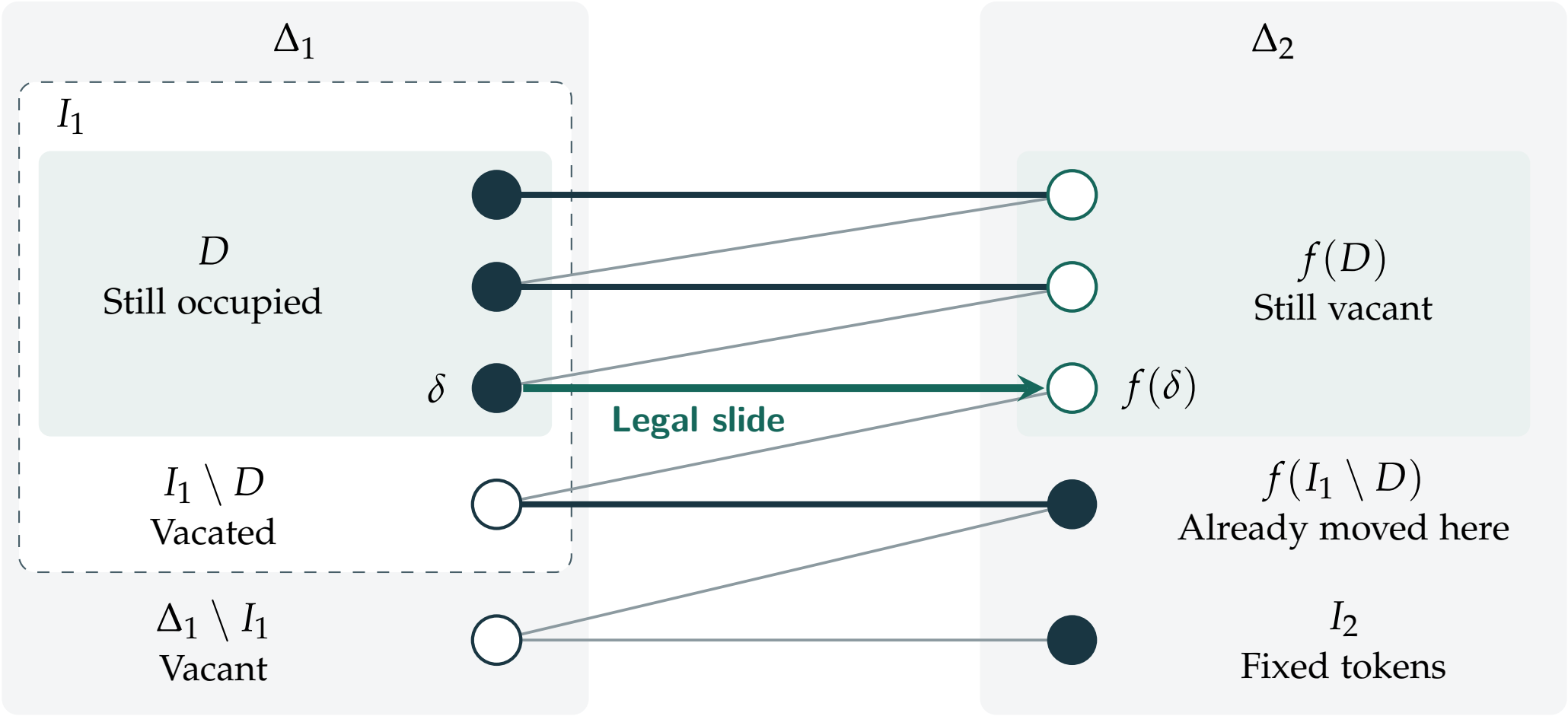
\begin{figure}[htb]
\centering
\begin{tikzpicture}[x=1cm,y=-1cm,font=\small,
  panel/.style={rounded corners=4pt,fill=mapink!5},
  group/.style={rounded corners=3pt,fill=mapteal!9},
  occupied/.style={circle,minimum size=4.2mm,inner sep=0pt,fill=mapink,draw=mapink},
  vacant/.style={occupied,fill=white,line width=.8pt},
  other/.style={draw=mapink!50,line width=.7pt},
  pair/.style={draw=mapink,line width=1.5pt}]
\fill[panel] (0,0) rectangle (5.1,6.2);
\fill[panel] (8.5,0) rectangle (13.6,6.2);
\node at (2.55,.34) {$\Delta_1$};
\node at (11.05,.34) {$\Delta_2$};
\draw[rounded corners=4pt,dashed,draw=mapink!80,fill=white] (.15,.7) rectangle (4.95,4.96);
\node at (.6,1) {$I_1$};
\fill[group] (.32,1.3) rectangle (4.78,3.78);
\fill[group] (8.82,1.3) rectangle (13.28,3.78);
\node[align=center] at (1.84,2.42) {$D$\\[-1pt]\footnotesize Still occupied};
\node[align=center] at (11.66,2.42) {$f(D)$\\[-1pt]\footnotesize Still vacant};
\node[align=center] at (1.84,4.37) {$I_1\setminus D$\\[-1pt]\footnotesize Vacated};
\node[align=center] at (11.66,4.37) {$f(I_1\setminus D)$\\[-1pt]\footnotesize Already moved here};
\node[align=center] at (1.84,5.55) {$\Delta_1\setminus I_1$\\[-1pt]\footnotesize Vacant};
\node[align=center] at (11.66,5.55) {$I_2$\\[-1pt]\footnotesize Fixed tokens};
\foreach \a/\b in {2.48/1.68,3.36/2.48,4.37/3.36,5.55/4.37,5.55/5.55}
 \draw[other] (4.3,\a)--(9.3,\b);
\foreach \y in {1.68,2.48,4.37} \draw[pair] (4.3,\y)--(9.3,\y);
\foreach \y in {1.68,2.48,3.36}{
 \node[occupied] at (4.3,\y) {};
 \node[vacant,draw=mapteal] at (9.3,\y) {};}
\foreach \y in {4.37,5.55}{
 \node[vacant] at (4.3,\y) {};
 \node[occupied] at (9.3,\y) {};}
\draw[->,>=stealth,draw=mapteal,line width=1.9pt] (4.53,3.36)--(9.06,3.36);
\node[anchor=east] at (4,3.36) {$\delta$};
\node[anchor=west] at (9.6,3.36) {$f(\delta)$};
\node[mapteal,font=\footnotesize\sffamily\bfseries] at (6.05,3.66) {Legal slide};
\end{tikzpicture}
\caption{A step in the proof of Lemma~\ref{matched}. Filled circles are occupied. Thick
edges form the matching, and the arrow shows the next slide. The destination $f(\delta)$ has
another neighbor, but that vertex has already been vacated. Only the relevant vertices and
edges are shown.}\label{tokens}
\end{figure}

Suppose $D\ne\varnothing$. Apply Lemma~\ref{forest} to $f(D)$ and $D$. Then some $f(\delta)$
has only its partner $\delta$ as a neighbor in $D$. Since $f(\delta)\in\Delta_2$, it has no
neighbor among the occupied vertices outside $D$. We may therefore slide the token from
$\delta$ to $f(\delta)$.

After this slide the occupied set has the same form with $D$ replaced by
$D\setminus\{\delta\}$. We can therefore repeat until $D$ is empty. Every token on $I_1$ is
movable.

Start again from $I$ and interchange the color classes to deal with $I_2$. The same proof
applies to $P$, since $b(P)=q$. Hence slides connect $P$ to $I$.
\end{proof}

\begin{proposition}\label{counts}
Under the respective hypotheses of Theorem~\ref{restrictions} we have
\[
 \mathrm{(i)}\quad |\A^{X_P}|=\sum_{i=1}^{\ell-b(P)}e_i-(q-b(P))\frac h2 ,
 \qquad
 \mathrm{(ii)}\quad |\A^{X_P}|=\sum_{i=1}^{r} e_i .
\]
\end{proposition}
\begin{proof}
(i) Let $I$ consist of the vertices of $P$ covered by a maximum matching in $\Gamma_P$.
Since $b(I)=|I|=b(P)$, Lemma~\ref{matched} gives $|\A^{X_I}|=\sum_{i=1}^{\ell-b(P)} e_i$. By
Corollary~\ref{drop}, passing from $I$ to $P$ decreases this number by $(q-b(P))h/2$.

(ii) Choose $S$ as in Theorem~\ref{restrictions}(ii). The matching condition holds in any
base $\Delta'$ of $\Phi$ containing $P$. Indeed, if $\Gamma'$ is its graph, then
$b_{\Gamma'}(S)=r$ by Lemma~\ref{basechange}. The subgraph on $P$ is unchanged, so every
neighbor of a member of $S$ lies in $\Delta'\setminus P$. Since $|\Delta'\setminus P|=r$, a
matching covering $S$ covers this complement as well.

For each $Y\in\A^{X_P}$ extend $\Delta_Y=P\cup\{\gamma\}$ to such a base $\Delta'$. Then
$\gamma$ is matched to a member of $S$. Hence the component $\Psi_{X_P}(Y)$ containing
$\gamma$ meets $S$, and the sum in \eqref{comparison-eq} is empty. Since $\dim X_S=\ell-r$
and $\dim X_P=r$, Proposition~\ref{comparison} and Lemma~\ref{matched} give
\[
 |\A^{X_P}|=|\A^{X_S}|-(\ell-2r)\frac h2
 =\sum_{i=1}^{\ell-r}e_i-\frac{\ell h}{2}+rh
 =\sum_{i=1}^r e_i .
\]
Here we used $\sum_{i=1}^\ell e_i=\ell h/2$ and $e_i+e_{\ell+1-i}=h$ from \eqref{basic}.
\end{proof}

\begin{remark}[The local--global formula for heights]\label{heightformula}
To obtain the result used in Lemma~\ref{existence}, M\"ucksch and R\"ohrle
apply \cite[Thm.~3.9]{MR} to the partition by height in \cite[\S5]{ABCHT}.
Formula \eqref{partition} gives a short proof of the local--global formula of Abe, Barakat,
Cuntz, Hoge and Terao \cite[Thm.~4.1]{ABCHT}. For this identity we can avoid the separate
verification in types $A_3$, $B_3$ and $C_3$ on p.~1345 of their paper.

For a root system $\Psi$ with positive system $\Psi^+$ we have \cite[Ch.~VI, \S1, no.~10,
Cor. to Prop.~29, p.~182]{Bou}
\[
             \htroot_\Psi(\alpha)=\frac12\sum_{\beta\in\Psi^+}(\alpha,\beta^\vee)
             \qquad(\alpha\in\Psi^+).
\]
Fix $\alpha\in\Phi^+$. For $Y\in\A^{H_\alpha}$ we compute the local height of $\alpha$ with
respect to $\Phi_Y^+=\Phi_Y\cap\Phi^+$. Since $\Phi_{H_\alpha}^+=\{\alpha\}$, applying
\eqref{partition} with $X=H_\alpha$ gives
\[
 \begin{aligned}
  \htroot_\Phi(\alpha)-1
   &=\frac12\sum_{\beta\in\Phi^+\setminus\{\alpha\}}(\alpha,\beta^\vee)\\
   &=\sum_{Y\in\A^{H_\alpha}}\frac12
        \sum_{\beta\in\Phi_Y^+\setminus\{\alpha\}}(\alpha,\beta^\vee)\\
   &=\sum_{Y\in\A^{H_\alpha}}\bigl(\htroot_{\Phi_Y}(\alpha)-1\bigr).
 \end{aligned}
\]
\end{remark}

\subsection{Freeness}
We recall Abe's combinatorial deletion theorem in terms of the
characteristic polynomial.

\begin{theorem}[Abe {\cite[Thm.~8.2]{AbeDel}}]\label{deletion}
Let $\B$ be a free arrangement and $H\in\B$. Then $\B\setminus\{H\}$ is free if and only if
\[
 |\B_Z|-|(\B_Z)^H|\text{ is a root of }\chi(\B_Z,t)
 \quad\text{for every } Z\in L(\B^H).
\]
\end{theorem}

When $\B$ and $\B\setminus\{H\}$ are both free, Terao's addition--deletion theorem \cite{Ter80},
\cite[Thms.~4.46 and~4.51]{OT} gives
\begin{equation}\label{ad}
 \B^H\text{ is free},\qquad
 \exp(\B^H)=\exp(\B)\setminus\{|\B|-|\B^H|\}.
\end{equation}

We shall apply Theorem~\ref{deletion} when we pass from $T$ to $P=T\cup\{\alpha\}$. In each
localization only the irreducible component containing $\alpha$ contributes to the
difference of the two numbers of hyperplanes. We record this reduction for use in both parts
of Theorem~\ref{restrictions}.

Let $Z\in L(\A)$ with $Z\subseteq X_P$. For each component $\Theta$ of $\Phi_Z$ put
\[
 \Delta_\Theta=\Delta_Z\cap\Theta,\qquad
 P_\Theta=P\cap\Theta,\qquad T_\Theta=T\cap\Theta.
\]
Since $P\subseteq\Delta_Z$, both $P_\Theta$ and $T_\Theta$ are subsets of the base
$\Delta_\Theta$ of $\Theta$. We regard $X_{P_\Theta}$ and $X_{T_\Theta}$ as flats of
$\A(\Theta)$ in $\Span_\R\Theta$.

\Needspace{9\baselineskip}
\begin{lemma}\label{reduction}
Let $\alpha\in P\subseteq\Delta$ and $T=P\setminus\{\alpha\}$. Suppose that $\A^{X_T}$ is
free. For each $Z\in L(\A^{X_P})$, let $\Theta$ be the component of $\Phi_Z$ containing
$\alpha$. Suppose that $\A(\Theta)^{X_{T_\Theta}}$ is free and that
\begin{equation}\label{localexp}
 |\A(\Theta)^{X_{T_\Theta}}|-|\A(\Theta)^{X_{P_\Theta}}|
       \in\exp(\A(\Theta)^{X_{T_\Theta}}).
\end{equation}
Then $\A^{X_P}$ is free with
\[
 \exp(\A^{X_P})=\exp(\A^{X_T})\setminus
       \bigl\{|\A^{X_T}|-|\A^{X_P}|\bigr\}.
\]
\end{lemma}
\begin{proof}
Put $\B=\A^{X_T}$ and $H=X_T\cap H_\alpha=X_P$. Then $H\in\B$ and $\B^H=\A^{X_P}$. For $Z\in
L(\B^H)$ we have, as in \cite[Lem.~4.1]{ATT},
\begin{equation}\label{loc}
 \B_Z=(\A_Z)^{X_T},\qquad (\B_Z)^H=(\A_Z)^{X_P}.
\end{equation}
Indeed, since $Z\subseteq X_T$, a hyperplane $K\cap X_T$ of $\B$ contains $Z$ precisely when
$K$ contains $Z$. Restricting the first equality to $H$ gives the second.

The product decomposition of $\A_Z$ has one factor for each component of $\Phi_Z$, together
with the empty arrangement on $Z$. Since $P$ differs from $T$ only by $\alpha$, the two
restrictions in \eqref{loc} agree on every factor except the one corresponding to $\Theta$.
The number of hyperplanes is additive on products and the characteristic polynomial is
multiplicative \cite[Lem.~2.50]{OT}. Thus
\[
 \begin{aligned}
 |\B_Z|-|(\B_Z)^H|
   &=|\A(\Theta)^{X_{T_\Theta}}|-|\A(\Theta)^{X_{P_\Theta}}|,\\
 \chi(\A(\Theta)^{X_{T_\Theta}},t)&\mid\chi(\B_Z,t).
 \end{aligned}
\]
By \eqref{localexp} this difference is an exponent of the free arrangement
$\A(\Theta)^{X_{T_\Theta}}$. Terao's factorization theorem therefore gives a root of
$\chi(\B_Z,t)$, as required in Theorem~\ref{deletion}. Thus the deletion $\B\setminus\{H\}$ is free, and \eqref{ad}
gives the assertion.
\end{proof}

\begin{proof}[\textbf{Proof of Theorem~\ref{restrictions}\textup{(i)}}]
For an independent set $I\subseteq\Delta$, let $E(I)$ be the multiset obtained by omitting
the $b(I)$ largest exponents of $\Phi$ and then $|I|-b(I)$ copies of $h/2$.
Proposition~\ref{size} ensures that there are enough such copies. By
Proposition~\ref{counts}(i), the sum of the exponents in $E(I)$ is $|\A^{X_I}|$.

We induct on $|P|$ for all irreducible root systems simultaneously. The case $P=\varnothing$
is the freeness of $\A$ recalled in Section~\ref{arrsys}. Suppose $P\ne\varnothing$. Take
any $\alpha\in P$ and put $T=P\setminus\{\alpha\}$. By induction $\A^{X_T}$ is free with
exponents $E(T)$.

By \eqref{mono}, $b(P)$ is either $b(T)+1$ or $b(T)$. We claim that
\[
 E(P)=E(T)\setminus\{d\},\qquad
 d=\begin{cases}
 e_{\ell-b(T)} &\text{if } b(P)=b(T)+1,\\
 h/2           &\text{if } b(P)=b(T).
 \end{cases}
\]
In the first case $|P|-b(P)=|T|-b(T)$ and $b(T)+1\le s$, so the additional exponent omitted
is $e_{\ell-b(T)}>h/2$. In the second case we omit one more copy of $h/2$, which exists
since $E(P)$ is well defined. Taking sums gives
\[
 |\A^{X_T}|-|\A^{X_P}|=d\in\exp(\A^{X_T}).
\]

For each $\Theta$ in Lemma~\ref{reduction}, the roots of $P_\Theta$ are mutually orthogonal
and $P_\Theta=T_\Theta\cup\{\alpha\}$. Since $|T_\Theta|<|P|$, induction gives the exponents
of $\A(\Theta)^{X_{T_\Theta}}$. The same calculation in $\Theta$, using its own exponents
and Coxeter number, proves \eqref{localexp}. Lemma~\ref{reduction} therefore gives freeness
with exponents $E(T)\setminus\{d\}=E(P)$.
\end{proof}

For part (ii) we need the following observation about the matching.

\begin{lemma}\label{inherit}
Suppose $P$ satisfies the hypothesis of Theorem~\ref{restrictions}\textup{(ii)}. If $Z\in
L(\A)$ and $Z\subseteq X_P$, then $P_\Theta$ satisfies the same hypothesis in each component
$\Theta$ of $\Phi_Z$.
\end{lemma}
\begin{proof}
Choose $S$ as in Theorem~\ref{restrictions}(ii). Since $Z\subseteq X_P$, we have
$P\subseteq\Delta_Z$. Extend $\Delta_Z$ to a base $\Delta'$ of $\Phi$. By
Lemma~\ref{basechange}, $b_{\Gamma'}(S)=|S|$. The vertices of $S$ are still isolated in
$\Gamma'[P]$, so their partners lie outside $P$. As $|\Delta'\setminus P|=|S|$, the matching
gives a bijection
\[
       f:\Delta'\setminus P\longrightarrow S
\]
such that $\beta$ and $f(\beta)$ are adjacent for every $\beta\in\Delta'\setminus P$.

Fix a component $\Theta$ and let $\beta\in\Delta_\Theta\setminus P_\Theta$. Its partner
$f(\beta)$ belongs to $S\subseteq P\subseteq\Delta_Z$. Thus both roots lie in $\Phi_Z$.
Since $(\beta,f(\beta))\ne0$, they lie in the same component. Hence
\[
 S_\Theta:=f(\Delta_\Theta\setminus P_\Theta)\subseteq S\cap\Theta,
 \qquad |S_\Theta|=\rk\Theta-|P_\Theta|.
\]
Every member of $S_\Theta$ is isolated in the subgraph on $P_\Theta$, since it was isolated
in the subgraph on $P$. Thus the restriction of $f$ to $\Delta_\Theta\setminus P_\Theta$
gives the required matching in $\Theta$.
\end{proof}

\begin{proof}[\textbf{Proof of Theorem~\ref{restrictions}\textup{(ii)}}]
Again we induct on $|P|$ for all irreducible root systems simultaneously. Put $r=\ell-|P|$
and choose $S$ as in the hypothesis.

Suppose first that $P$ consists of mutually orthogonal roots.
Since $S\subseteq P$, we have
\[
 r=b(S)\le b(P)\le|\Delta\setminus P|=r.
\]
Thus $b(P)=r$. By \eqref{null} we have $r\le s$ and
\[
 \ell-2r=|P|-b(P)\le\ell-2s.
\]
Hence $r=s$. Part (i) removes the $s$ exponents greater than $h/2$ and all $\ell-2s$ copies
of $h/2$, leaving $e_1,\ldots,e_r$.

Suppose now that $\Gamma[P]$ contains an edge. Choose a leaf $\delta$ of a nontrivial
component of $\Gamma[P]$ and let $\alpha$ be its unique neighbor there. Put
$T=P\setminus\{\alpha\}$.

We claim that $T$ also satisfies the hypothesis of (ii). Indeed, removing $\alpha$ leaves
$\delta$ isolated in $\Gamma[T]$. Neither $\delta$ nor $\alpha$ belongs to $S$, since each
has a neighbor in $P$. Thus we may add the edge $\{\delta,\alpha\}$ to the matching between
$S$ and $\Delta\setminus P$. The resulting matching pairs $S\cup\{\delta\}$ with
$\Delta\setminus T$. All $r+1$ members of $S\cup\{\delta\}$ are isolated in $\Gamma[T]$.

By induction $\A^{X_T}$ is free with exponents $e_1,\ldots,e_{r+1}$. By
Proposition~\ref{counts}(ii),
\[
 |\A^{X_T}|-|\A^{X_P}|=\sum_{i=1}^{r+1}e_i-\sum_{i=1}^r e_i=e_{r+1}.
\]

It remains to verify \eqref{localexp}. Let $Z$ and $\Theta$ be as in Lemma~\ref{reduction}.
Since $Z\subseteq X_P\subseteq X_T$, Lemma~\ref{inherit} applies to both $P$ and $T$.
Put $\ell_\Theta=\rk\Theta$ and $j=\ell_\Theta-|T_\Theta|$.
Write $e_1^\Theta\le\cdots\le e_{\ell_\Theta}^\Theta$ for the exponents of $\Theta$.
By induction $\A(\Theta)^{X_{T_\Theta}}$ is free with exponents
$e_1^\Theta,\ldots,e_j^\Theta$. Since $P_\Theta=T_\Theta\cup\{\alpha\}$,
Proposition~\ref{counts}(ii) in $\Theta$ gives
\[
 |\A(\Theta)^{X_{T_\Theta}}|-|\A(\Theta)^{X_{P_\Theta}}|
 =\sum_{i=1}^j e_i^\Theta-\sum_{i=1}^{j-1}e_i^\Theta=e_j^\Theta.
\]
Thus \eqref{localexp} holds. Lemma~\ref{reduction} now removes $e_{r+1}$ from the exponents
of $\A^{X_T}$, as required.
\end{proof}

\section{The flag}\label{flags}
\begin{proof}[\textbf{Proof of Theorem~\ref{main}}]
Suppose first that $\Phi$ is irreducible. The assertion is immediate in rank one. In higher
rank put $s=\nu(\Gamma)$ as in Proposition~\ref{size}.

Start with $P=\Delta$. At step $i$, choose a leaf $\delta_i$ of $\Gamma[P]$, record it and
delete its unique neighbor $\beta_i$ from $P$. This deletes all edges incident with
$\beta_i$. In particular, $\delta_i$ remains in $P$ and is now isolated. As long as an edge
remains, some component of the forest $\Gamma[P]$ has a leaf, so we can continue.

Suppose we stop after $k$ steps and let $J$ be the set of remaining vertices. The recorded
leaves are all in $J$, and the pairs $\{\delta_i,\beta_i\}$ form a matching, so $k\le s$.
Since $J$ is independent, no edge has both endpoints in $J$. Choose one endpoint outside $J$
from each edge of a maximum matching. The edges are disjoint, so we have chosen $s$ distinct
vertices among the $k$ deleted vertices. Hence $s\le k$ and $k=s$.

List the recorded leaves in any order $\delta'_1,\ldots,\delta'_s$, and the other members of
$J$ in any order $\eta_1,\ldots,\eta_{\ell-2s}$. We claim that the required order is
\[
 \underbrace{\delta'_1,\ldots,\delta'_s}_{\text{(1)}},\qquad
 \underbrace{\eta_1,\ldots,\eta_{\ell-2s}}_{\text{(2)}},\qquad
 \underbrace{\beta_s,\ldots,\beta_1}_{\text{(3)}}.
\]
Let $P$ now denote the set of roots in an initial segment of this order.

\smallskip\noindent
(1) If $P$ consists of the first $i$ leaves in the chosen order, each has a distinct partner
among the deleted vertices. Hence $b(P)=i$, and Theorem~\ref{restrictions}(i) removes the
$i$ largest exponents.

\smallskip\noindent
(2) On adjoining the first $j$ other members of $J$, the set $P$ is still independent. The
matching covers all $s$ recorded leaves, so $s\le b(P)\le\nu(\Gamma)=s$. By
Theorem~\ref{restrictions}(i) we therefore remove $j$ copies of $h/2$ in addition to the $s$
largest exponents. These are the next $j$ largest by Proposition~\ref{size}.

\smallskip\noindent
(3) When $\beta_s,\ldots,\beta_{i+1}$ have been adjoined, we have
\[
       P=\Delta\setminus\{\beta_1,\ldots,\beta_i\},\qquad
       \dim X_P=i .
\]
The set $P$ is exactly the set of vertices left after $i$ deletions in the original
construction. Hence $\delta_1,\ldots,\delta_i$ are isolated in $\Gamma[P]$, and the recorded
pairs match them to all $i$ vertices outside $P$. Theorem~\ref{restrictions}(ii) gives the
exponents $e_1,\ldots,e_i$. Taking $i=s,s-1,\ldots,1$ gives the flag down to a line. The
final intersection with $H_{\beta_1}$ gives the origin.

For a product, choose a flag in each irreducible factor. The exponents of a product are the
multiset union of the exponents of the factors, by \cite[Prop.~4.28]{OT}. A restriction in
one factor leaves the others unchanged. At each step choose a factor containing a largest
remaining exponent and take the next hyperplane in its order, allowing a line to be
restricted to the origin. This removes one largest exponent of the
product at every step. The exponents of the factors can be read from
the heights of their positive roots by \eqref{height}.
\end{proof}

\medskip
Suppose again that $\Phi$ is irreducible. For every witness $(Y_r)_{r=0}^\ell$, Terao's
factorization theorem and \eqref{basic} give
\[
 \chi(\A,t)=(-1)^{\ell-r}\chi(\A^{Y_r},t)\,\chi(\A^{Y_{\ell-r}},h-t).
\]
Indeed, the missing factors $t-e_{r+1},\ldots,t-e_\ell$ correspond under $e\mapsto h-e$ to
the first $\ell-r$ exponents.

If we use the order $\delta_1,\ldots,\delta_s$ in step (1), the matched pair
$\{\delta_i,\beta_i\}$ realizes this symmetry, since its two restrictions
remove $e_{\ell+1-i}$ and $e_i$.

\begin{corollary}\label{twoflats}
Under the hypotheses of Theorem~\ref{restrictions}(ii), there is a
simple-root witness for the given base containing both $X_S$ and $X_P$.
\end{corollary}
\begin{proof}
If $r=0$, then $X_S=V$ and $X_P=\{0\}$, so Theorem~\ref{main}
suffices. Suppose $r>0$. Put $C=\Delta\setminus P$. The vertices of $S$ are isolated in $\Gamma[P]$,
so all their neighbors lie in $C$. As $|C|=|S|=b(S)=r$, a matching
pairs $S$ bijectively with $C$. By Lemma~\ref{forest}, some vertex of
$S$ has its partner as its only neighbor in $C$. Record this leaf and
delete its partner. The same argument applies to the remaining pairs.
Thus we can record all of $S$ and delete all of $C$ first.

Continue the construction on $\Gamma[P]$. List $S$ first among the
recorded leaves. The first $r$ roots give $X_S$. The last $r$ roots are
the vertices of $C$ in reverse order of deletion, so just before them
we reach $X_P$.
\end{proof}

\Needspace{9\baselineskip}
\begin{example}\label{e8}
The exponents of $E_8$ are $1,7,11,13,17,19,23,29$ \cite[\S3.7, Table~1]{Hum}. With the
numbering below, choose the pairs $(\delta_i,\beta_i)$ in the order
$(2,4),(5,6),(7,8),(1,3)$. Removing $4,6,8,3$ leaves $J=\{1,2,5,7\}$. By
Theorem~\ref{restrictions}(i), taking $2,5,7,1$ in this order removes the exponents
$29,23,19,17$ successively. Since every vertex of $J$ was recorded, step (2) is empty. In
step (3) we adjoin $3,8,6,4$ in this order.

After adjoining $3$ the set $P$ contains the adjacent vertices $1$ and $3$, so part (i) no
longer applies. The isolated vertices $2,5,7$ can be matched to $4,6,8$, so part (ii) gives
the exponents $(1,7,11)$. On adjoining $8$, the vertices $2,5$ still match to $4,6$. Thus
part (ii) gives $(1,7)$.

In particular, taking $S=\{2,5\}$ and $P=\{1,2,3,5,7,8\}$, we see
that the above witness contains both $X_S$ and $X_P$, as in
Corollary~\ref{twoflats}.

The diagrams show $P$ after adjoining $3$ and then $8$. Dark vertices represent $S$, gray
vertices $P\setminus S$ and white vertices $\Delta\setminus P$. The thick edges give the
matching.
\begin{center}
\smallskip
\begin{tikzpicture}
\Eeightgraphs
\end{tikzpicture}
\par\smallskip
\end{center}
Adjoining $6$ leaves $4$ outside $P$, matched to the isolated vertex $2$. Part (ii) gives a
line with exponent $1$, and adjoining $4$ gives the origin.

What if we chose $6$ or $4$ in place of $8$? Put $P=\{1,2,3,5,7,v\}$.
Since $P$ is a base of $\Phi_{X_P}$, the components of $\Gamma[P]$ give
the type of $X_P$. The last column follows from (ii) for $v=8$ and
from \cite[Table~C.23]{OT} for $v=6,4$, using freeness
\cite[Thm.~1.1]{OT93} and Terao's factorization theorem \cite{Ter81}.
\[
\renewcommand{\arraystretch}{1.12}
\setlength{\arraycolsep}{8pt}
\begin{array}{@{}clcc@{}}
 \toprule
 v & \text{Components of }\Gamma[P] &\text{Type of } X_P & \exp(\A^{X_P})\\ \midrule
 8 & \{2\},\{5\},\{1,3\},\{7,8\} & A_1^2\times A_2^2 & (1,7)\\
 6 & \{2\},\{1,3\},\{5,6,7\}     & A_1\times A_2\times A_3 & (1,7)\\
 4 & \{7\},\{1,2,3,4,5\}        & A_1\times D_5 & (1,5)\\
 \bottomrule
\end{array}
\]
For $v=4$ the branches at $4$ have lengths $1,1,2$, giving $D_5$.
For $v=6$ only $2$ is isolated, yet the exponents are still $1,7$.
Thus the condition in (ii) is sufficient but need not be necessary.
\end{example}

\subsection{Prescribing the matching and the first root}

The construction in the proof of Theorem~\ref{main} gives
a maximum independent set $J$ consisting of the remaining
vertices and a maximum matching $M$ consisting of the
recorded pairs. It is natural to ask which pairs $(J,M)$
can arise in this way. The following proposition shows
that $J$ and $M$ can be prescribed independently.

\begin{proposition}\label{firstroot}
Suppose that $\Phi$ is irreducible of rank at least two.
Let $J$ be a maximum independent set of $\Gamma$ and
$M$ a maximum matching of $\Gamma$. Then the construction
in the proof of Theorem~\ref{main} can be carried out
so that the remaining vertices form $J$ and the recorded
pairs form $M$.

Moreover, a simple root can occur first in this construction
if and only if it belongs to a maximum independent set
of $\Gamma$.
\end{proposition}

\begin{proof}
Put $s=\nu(\Gamma)$. An independent set contains at most one endpoint of each edge of $M$.
Counting also the $\ell-2s$ unmatched vertices gives an upper bound of $\ell-s$. The
construction of Theorem~\ref{main} attains this bound. Hence $|J|=\ell-s$ and
$C:=\Delta\setminus J$ has size $s$.

Each edge of $M$ meets $C$ since $J$ is independent. The $s$ edges are disjoint and $|C|=s$,
so each edge meets $C$ in exactly one vertex and together they cover $C$. Let $D\subseteq J$
consist of the other endpoints. Thus $M$ pairs $D$ bijectively with $C$.

By Lemma~\ref{forest}, some $\delta\in D$ has only its partner $\beta$ as a neighbor in
$C$. All neighbors of $\delta$ lie in $C$ since $J$ is independent. Hence $\delta$ is a
leaf of $\Gamma$. Record $\delta$ and delete $\beta$. The remaining matching pairs
$D\setminus\{\delta\}$ with $C\setminus\{\beta\}$, and every remaining neighbor of a vertex
of $D\setminus\{\delta\}$ lies in $C\setminus\{\beta\}$. Repeating this step records all of
$D$ and deletes all of $C$. The remaining set is $J$, so the procedure stops.

The first root is a recorded leaf, so it belongs to the remaining set. Conversely, take
$\alpha\in J$. If $\alpha$ is unmatched, choose a neighbor $\beta$ of $\alpha$, which
exists by connectedness and belongs to $C$. Replace the edge of $M$ at $\beta$ by
$\{\alpha,\beta\}$. The new matching is still maximum. Thus we may arrange that $\alpha\in
D$ and put $\alpha$ first when ordering the recorded leaves.
\end{proof}

In particular, for any maximum independent set $J$ of
$\Gamma$, there exists a simple-root witness for the
given base containing $X_J$. Indeed, the first $|J|$
roots in the construction are precisely the members of $J$.

In Example~\ref{d6} the only independent set of size four is $\{1,3,5,6\}$. Thus precisely
these four vertices can come first in the construction.

In Example~\ref{e8}, we may replace $J=\{1,2,5,7\}$
by $J'=\{2,3,6,8\}$ while keeping the same maximum
matching. Indeed, we may record the pairs
$(2,4),(3,1),(8,7),(6,5)$ in this order.

\begin{remark}\label{fixedbase}
The construction in the proof of Theorem~\ref{main}
does not give all simple-root witnesses. Indeed, in types
$A_\ell$ and $B_\ell$, every $r$-dimensional restriction
is free with exponents $e_1,\ldots,e_r$
\cite[Prop.~2.16 and Rem.~3.17]{OST}.
Thus every complete flag of flats is a witness.
However, if $\ell\ge3$ is odd, the unique maximum independent
set of $\Gamma$ is $\{1,3,\ldots,\ell\}$ in the usual
numbering. Hence only the odd-numbered vertices can occur
first in our construction by Proposition~\ref{firstroot}.

In type $D_4$, no simple-root witness for the given base
starts with the central vertex. Take the base
\[
 x_1-x_2,\quad x_2-x_3,\quad x_3-x_4,\quad x_3+x_4
\]
with central root $x_2-x_3$. Whatever the second root,
the resulting plane has the form $(u,u,u,v)$ up to
signs and a permutation of the coordinates.
For $1\le i<j\le3$, the hyperplanes $x_i-x_j=0$
contain the plane, whereas $x_i+x_j=0$ restrict to
$u=0$. The hyperplanes $x_i\pm x_4=0$ for $1\le i\le3$
restrict to $u\pm v=0$. Thus the restriction consists
of only three lines. The first two exponents of $D_4$
are $1,3$ \cite[\S3.7, Table~1]{Hum}, which would require
four lines by Terao's factorization theorem.

If we allow a change of base, however, any reflecting
hyperplane can be prescribed as the first flat of a
simple-root witness by Theorem~\ref{extension} with $q=1$.
For example, in type $D_4$ the order $1,3,4,2$ gives a simple-root
witness by the construction in the proof of Theorem~\ref{main}.
Let $w\in W$ be the cyclic permutation of the first three coordinates
such that $w(\alpha_1)=\alpha_2$. Applying $w$ to this witness gives a
simple-root witness for the base $w\Delta$ whose first hyperplane is
$H_{\alpha_2}$.
\end{remark}

\subsection{Prescribing a flat}

To prescribe a flat we allow a change of base.

Let $(W,S)$ be a finite Coxeter system with diagram $\Gamma$.
Two generators are adjacent in $\Gamma$ exactly when they do not
commute. For $I\subseteq S$ and $w\in W$, write
\[
 W_I=\langle I\rangle,\qquad
 wIw^{-1}=\{wsw^{-1}\mid s\in I\}.
\]
A \emph{parabolic subgroup} of $W$ is a conjugate of
some $W_I$. It is abelian if and only if $I$ is independent in $\Gamma$.
In this case it has type $A_1^q$, where $q=|I|$ is its rank.

\begin{lemma}\label{overlap}
Let $(W,S)$ be a finite Coxeter system and let
$I\subseteq S$ be independent. There exist $w\in W$ and a maximum
independent set $J$ of $\Gamma$ such that $wIw^{-1}\subseteq J$.
In particular, every abelian parabolic subgroup of $W$
is contained in an abelian parabolic subgroup of maximum
rank. Thus all inclusion-maximal abelian parabolic
subgroups of $W$ have the same rank.
\end{lemma}

\begin{proof}
Choose $w\in W$ with $I':=wIw^{-1}\subseteq S$ and
a maximum independent set $J$ of $\Gamma$ so that
$|I'\cap J|$ is as large as possible. Suppose that
$T=I'\setminus J$ is nonempty.

Every $s\in T$ has at least two neighbors in $J$.
Indeed, if $s$ had none, we could add $s$ to $J$.
If it had just one, say $t$, then $t\notin I'$ by
independence. Replacing $t$ by $s$ would give a maximum
independent set meeting $I'$ in one more vertex.

Let $B$ be the set of neighbors in $J$ of the vertices
of $T$. Let $\mathbf c$ be a word in which each member
of $T\cup B$ occurs exactly once. Since $W$ is finite,
$\mathbf c^N$ represents the identity for some positive
integer $N$. By Tits' word property
\cite[Thm.~3.3.1(i)]{BB}, there is a sequence of braid
moves and cancellations of adjacent equal letters
taking $\mathbf c^N$ to the empty word.

Consider the first move in this sequence other than
interchanging two commuting letters. Between any two
consecutive occurrences of a letter $x$ in $\mathbf c^N$
there is one occurrence of each neighbor of $x$ in
$T\cup B$. This remains true after any sequence of
commutations, since a neighbor of $x$ cannot pass either
occurrence of $x$.

Every vertex of $T\cup B$ has at least one neighbor
in $T\cup B$. Hence the first such move cannot be a
cancellation. It must therefore be a braid move of
length at least three. Since $T$ and $B$ are independent,
the two letters involved are $s\in T$ and $t\in B$.

Now $s$ has at least two neighbors in $B$, so there
are at least two letters between any two consecutive
occurrences of $s$. In particular, $sts$ cannot occur
as a consecutive subword. Since every alternating word
in $s,t$ of length at least four contains $sts$, the
move must have length three and replace $tst$ by $sts$.

The occurrence of $tst$ also shows that $s$ is the
only neighbor of $t$ in $T$. Since $t\in J$, it
commutes with every member of $I'\cap J$. Thus both
$s$ and $t$ commute with every member of
$I'\setminus\{s\}$. The relation $tst=sts$ gives
$(st)s(st)^{-1}=t$, and hence
\[
 (st)I'(st)^{-1}=(I'\setminus\{s\})\cup\{t\}.
\]
Since $s\notin J$ and $t\in J\setminus I'$, this
conjugate meets $J$ in one more vertex, a contradiction.
Therefore $wIw^{-1}\subseteq J$.

It follows that $W_I\subseteq w^{-1}W_Jw$.
Since $J$ is maximum, $W_J$ has the largest possible
rank among abelian parabolic subgroups. Conjugating
this inclusion proves the assertion for every abelian
parabolic subgroup.
\end{proof}

Serre \cite[\S\S4.1, 4.6 and Prop.~4.7]{Ser} calls a subgroup
generated by commuting reflections a \emph{cube} and
proves that every cube in a finite Coxeter group is
contained in a cube of maximum rank. Lemma~\ref{overlap}
gives an analogous result for abelian parabolic subgroups.
The two maximum ranks may differ. For example, in type
$B_2$ the two coordinate reflections generate a cube
of rank two, whereas every abelian parabolic subgroup
has rank at most one.

Reimann, Santos Rego, Schwer and Varghese
\cite[Prop.~4.5]{RSSV} characterize conjugacy of
abelian standard parabolic subgroups of the same rank
by successive replacements of a generator $s$ by a
generator $t$ for which $st$ has odd order, preserving
independence at each step. The conjugation in the proof
of Lemma~\ref{overlap} is such a replacement with
$st$ of order three.

\begin{proof}[\textbf{Proof of Theorem~\ref{extension}}]
Identify each simple root with its reflection. Lemma~\ref{overlap} gives $w\in W$ and a
maximum independent set $J$ such that $wX_P=X_{P'}$ for some $P'\subseteq J$. Conjugation
preserves restriction exponents, and $b(P')=b(P)$ by Lemma~\ref{basechange} and the
observation following it. We may therefore assume $P\subseteq J$. The case $\ell=1$ is
immediate, so assume $\ell\ge2$.

\smallskip
\noindent\emph{A witness for the restriction \(\mathcal A^{X_P}\).}
Put $a=b(P)$. We claim that some maximum matching $M$ of $\Gamma$
covers exactly $a$ vertices of $P$.
Start with a maximum matching of $\Gamma_P$, which
covers exactly $a$ vertices of $P$. If the matching
is not maximum in $\Gamma$, then it admits an
augmenting path by Berge's theorem \cite[Thm.~1]{Berge}.
The edges of this path alternate between edges outside
and inside the matching, and both endpoints are
unmatched. Exchanging the two sets of edges increases
the size of the matching by one. Both endpoints become
matched, while every previously matched vertex remains
matched.

Repeating this operation gives a maximum matching $M$
of $\Gamma$ covering at least $a$ vertices of $P$.
Since $P$ is independent, the edges of $M$ meeting
$P$ form a matching in $\Gamma_P$. Hence $M$ covers
at most $b(P)=a$ vertices of $P$. This proves the claim.

Apply Proposition~\ref{firstroot} to $J$ and $M$. Let $D$ be the set of
recorded leaves and let $\beta_1,\ldots,\beta_s$ be the deleted vertices
in order. The vertices of $J$ covered by $M$ are precisely those of $D$.
Since $P\subseteq J$, we have
\[
                     |P\cap D|=a.
\]
Within $X_P$, take successive intersections with the hyperplanes corresponding to
\[
 \underbrace{D\setminus P}_{\text{in any order}},\qquad
 \underbrace{J\setminus(P\cup D)}_{\text{in any order}},\qquad
 \beta_s,\ldots,\beta_1 .
\]
For $U\subseteq D\setminus P$, the matching $M$ pairs the $a+|U|$
vertices of $(P\cap D)\cup U$ with distinct vertices outside $J$.
Together with \eqref{mono} this gives
\[
        a+|U|\le b(P\cup U)\le b(P)+|U|=a+|U|.
\]
Thus each root of the first group increases the matching number by one,
while $|P\cup U|-b(P\cup U)=q-a$ stays constant. By
Theorem~\ref{restrictions}(i) these steps remove the remaining $s-a$
exponents above $h/2$, largest first.

The matching number is now $s$ and stays $s$ throughout the second
group. Each step removes one copy of $h/2$ until we reach $X_J$.
From $X_J$ on, step (3) of the proof of Theorem~\ref{main} applies.
This proves flag-accuracy of $\A^{X_P}$.

\smallskip
\noindent\emph{A witness for \(\mathcal A\) passing through \(X_P\).}
Condition (a) implies (b) by definition. By Theorem~\ref{restrictions}(i),
passing from $V$ to $X_P$ omits the $a$ largest exponents and $q-a$
copies of $h/2$. Exactly $s$ exponents exceed $h/2$. If $q\le s$, the
omitted exponents are the $q$ largest precisely when $a=q$. If $q\ge s$,
we must omit all $s$ exponents above $h/2$. The next $q-s$ are copies
of $h/2$ since $q-s\le q-a\le\ell-2s$ by Proposition~\ref{size}. Thus in this case the
condition is $a=s$. This proves the equivalence of (b) and (c).

Assume (c). We have $|P\cap D|=\min\{|P|,|D|\}$, so one set contains
the other. If $P\subseteq D$, list $P$ first among the recorded leaves.
If $D\subseteq P$, list $P\setminus D$ first among the other vertices
of $J$. In either case the first $q$ roots in the construction of
Theorem~\ref{main} form $P$. This proves (a). Applying $w^{-1}$ gives
the required flags for the original flat.
\end{proof}

\begin{example}\label{dnflat}
The implication \textup{(b)}~$\Rightarrow$~\textup{(a)}
in Theorem~\ref{extension} can fail for other types of
flats in arbitrarily high rank.

Let $\A$ be the arrangement of type $D_\ell$, $\ell\ge5$,
with hyperplanes $x_i\pm x_j=0$ for $1\le i<j\le\ell$.
Put $r=\lfloor\ell/2\rfloor$ and take the $r$-dimensional flat
\[
 X=\{x_{r+1}=\cdots=x_\ell=0\}.
\]
Then $X$ has type $D_{\ell-r}$, where $D_3=A_3$, and
$\A^X$ has type $B_r$. In particular, $\A^X$ is
flag-accurate by Theorem~\ref{main}, and its exponents
$1,3,\ldots,2r-1$ are the first $r$ exponents of $\A$.

Suppose that a witness for $\A$ contains $X$.
Its $(r+1)$-dimensional member $Y$ contains $X$.
By \cite[\S3.7, Table~1]{Hum}, we must have
\[
 \exp(\A^Y)=\{1,3,\ldots,2r-1,\ell-1\}.
\]

Since $X\subseteq Y$, the equations defining $Y$ involve
only the last $\ell-r$ coordinates. As $\dim Y=r+1$,
each of these coordinates is either $0$ or $\pm u$
for a single parameter $u$.
The restriction contains all the hyperplanes
$x_i\pm x_j=0$ for $1\le i<j\le r$ and $x_i\pm u=0$
for $1\le i\le r$. It also contains $u=0$, since
$\ell-r\ge3$. The coordinate hyperplanes $x_i=0$
for $1\le i\le r$ occur precisely when some of the
last $\ell-r$ coordinates vanish identically.
By \cite[Props.~6.82 and~6.84]{OT}, we have
\[
 \exp(\A^Y)=
 \begin{cases}
 \{1,3,\ldots,2r-1,2r+1\}
   &\text{if some of the last coordinates vanish identically},\\
 \{1,3,\ldots,2r-1,r+1\}
   &\text{otherwise}.
 \end{cases}
\]
Since $r+1<\ell-1<2r+1$, neither is possible.
Thus no witness for $\A$ contains $X$.
\end{example}

\subsection{Bases of logarithmic derivations along a flag}\label{bases}
Abe, Terao and Tran \cite[Thm.~2.9]{ATT} showed how to obtain a basis of logarithmic
derivations on a hyperplane by restricting all but one member of a given homogeneous basis
when the arrangement and the deletion are free. We apply their theorem successively along a
flag.

\begin{proposition}\label{jac}
Let $\theta_1,\ldots,\theta_\ell$ be a homogeneous basis of $D(\A)$ with $\deg\theta_i=e_i$.
If $X$ is a flat as in Theorem~\ref{restrictions} or a $W$-translate of such a flat, then
some subset of this basis restricts to a basis of $D(\A^X)$.

For any fixed witness $Y_1\subset\cdots\subset Y_\ell=V$, we may permute the $\theta_i$ of
equal degree so that
\[
                   \theta_1^{Y_r},\ldots,\theta_r^{Y_r}
\]
form a basis of $D(\A^{Y_r})$ for every $1\le r\le\ell$.
\end{proposition}
\begin{proof}
Consider a chain of hyperplane restrictions starting at $V$ in which every restriction is
free and each step omits one exponent. At each step the deletion is free by Terao's
addition--deletion theorem \cite{Ter80}, \cite[Thm.~4.51]{OT}. By \cite[Thm.~2.9]{ATT}, we
can omit one member of the current basis and restrict the others to obtain a basis at the
next step. Since successive restrictions agree with direct restriction, each basis so
obtained consists of restrictions of members of the original basis.

For $X=X_P$ in Theorem~\ref{restrictions}(i), take the roots of $P$ in any order. The proof
of (i) shows that each step omits one exponent. In Theorem~\ref{restrictions}(ii), follow
the witness given by Corollary~\ref{twoflats} down to $X_P$. For a translate of $X_P$,
translate the whole chain. This proves the first assertion.

Now fix a witness and proceed from $r=\ell$ down to $r=2$. Give index $r$ to the original
derivation whose restriction is omitted in passing from $Y_r$ to $Y_{r-1}$. Give index $1$
to the remaining derivation. The step from $Y_r$ to $Y_{r-1}$ removes the exponent $e_r$.
Hence the derivation assigned index $r$ has degree $e_r$, and the one left on $Y_1$ has
degree $e_1$. We have therefore permuted only derivations of equal degree. When we reach
$Y_r$, precisely the derivations with indices $r+1,\ldots,\ell$ have been omitted. This
proves the second assertion.
\end{proof}

\begin{example}\label{d6basis}
We return to the witness $5,3,6,1,2,4$ of Example~\ref{d6}. We show why we may have to
interchange the two derivations of degree five. Take $\alpha_i=x_i-x_{i+1}$ for $1\le i\le5$
and $\alpha_6=x_5+x_6$. Put
\[
 D_m=\sum_{i=1}^6 x_i^m\frac{\partial}{\partial x_i}
       \quad(m=1,3,5,7,9),\qquad
 E=\sum_{i=1}^6\left(\prod_{j\ne i}x_j\right)\frac{\partial}{\partial x_i}.
\]
We begin with the following order of the standard basis in \cite[Example~5.2]{ATT}.
\[
                          D_1,\ D_3,\ E,\ D_5,\ D_7,\ D_9 .
\]
Here $D_{2i-1}$ and $E$ are denoted by $\tau_i$ and $\eta$, respectively, in that example.

The first two steps remove the exponents $9$ and $7$, so we must omit $D_9$ and $D_7$ in
that order. At the next step we reach
\[
 Y_3=H_{\alpha_5}\cap H_{\alpha_3}\cap H_{\alpha_6}
     =\{(u,v,w,w,0,0)\mid u,v,w\in\R\}.
\]
Every coefficient of $E$ vanishes on $Y_3$, since $x_5=x_6=0$ there. Thus $E$ must be
omitted at this step. By Proposition~\ref{jac}, the restrictions of $D_1,D_3,D_5$ form a
basis on $Y_3$. Interchanging $E$ and $D_5$ gives the order
\[
                         D_1,\ D_3,\ D_5,\ E,\ D_7,\ D_9
\]\nopagebreak
for which the first $r$ members restrict to a basis on $Y_r$ for every $r$.
\end{example}

\subsection{Green's condition}\label{green}

We return to the question raised at the end of the
introduction of \cite{ATT}. Following Green
\cite[Def.~4.4.1]{Gre}, we call a nonempty set $T$
of mutually orthogonal positive roots \emph{strongly
orthogonal} if no root in $\Phi^+\setminus T$ is
nonorthogonal to exactly one member of $T$.
For $|T|=2$, this is precisely related orthogonality
in the sense of \cite[Def.~1.3 and Rem.~1.4]{ATT}.

We first show that, for a set of mutually orthogonal
simple roots satisfying a bound on its cardinality,
it suffices to check Green's condition on the
simple roots.

\begin{proposition}\label{greensimple}
Let $\Phi$ be irreducible and let $T\subseteq\Delta$
be a nonempty independent set with $2|T|\leq\ell$.
Then $T$ is strongly orthogonal if and only if no
vertex of $\Delta\setminus T$ has exactly one
neighbor in $T$.
\end{proposition}

\begin{proof}
The necessity is clear. Suppose that every vertex
having a neighbor in $T$ has at least two neighbors
in $T$. Let $N$ be the set of all neighbors of $T$
in $\Gamma$.

\medskip
\noindent
\textit{Claim 1.} For every $\alpha\in T$, we have
\[
 b(T\setminus\{\alpha\})=b(T)=|N|.
\]

Fix $\alpha\in T$. Consider the forest with vertex
set $T\cup N$ and edge set $E(\Gamma_T)$.
Every component containing an edge has at least
two leaves, all of which belong to $T$.
Choose a leaf different from $\alpha$, match it to
its unique neighbor and delete both vertices.
Every remaining vertex of $N$ still has at least
two neighbors in $T$, since the deleted leaf was
adjacent only to the deleted vertex of $N$.

Repeating this procedure gives a matching covering
$N$ and avoiding $\alpha$. Since every edge of
$\Gamma_T$ has an endpoint in $N$, we obtain
\[
 |N|\leq b(T\setminus\{\alpha\})
      \leq b(T)\leq |N|,
\]
where the second inequality follows from
\eqref{mono}. This proves Claim~1.

In particular, $|N|\leq |T|-1$. Thus
\[
 |T\cup N|\leq 2|T|-1<\ell.
\]
Choose $\delta\in\Delta\setminus(T\cup N)$.
Since $T\cup\{\delta\}$ consists of mutually
orthogonal simple roots, we have $\delta\in\Omega_T$.

\medskip
\noindent
\textit{Claim 2.} We have $\Span_\R\Omega_T=X_T$.

Put
\[
 M=\Span_\R(T\cup\Omega_T).
\]
Since $\Omega_T\subseteq X_T=(\Span_\R T)^\perp$,
it suffices to show that $M=V$.

Suppose otherwise. Consider the path in $\Gamma$
from $\delta$ to a simple root outside $M$.
Let $\eta$ be the first vertex on this path outside
$M$, and let $\xi$ be the last vertex before $\eta$
that does not belong to $T$.
Thus $\xi\in M$ and every vertex strictly between
$\xi$ and $\eta$ belongs to $T$.

Put $I=T\cup\{\eta\}$. Since every simple root
outside $T\cup N$ belongs to $\Omega_T$, we have
$\eta\in N$. Thus $\eta$ has at least two neighbors
in $T$. As $T$ is independent, $\eta$ is the unique
vertex of degree at least two in $\Gamma[I]$.

Let $W_I=\langle s_\theta\mid\theta\in I\rangle$.
Choose $w\in W_I$ such that $wI=-I$
\cite[\S1.4]{Hum}. Since $-w$ permutes the members
of $I$ and preserves their inner products, it fixes
$\eta$. Hence $w\eta=-\eta$ and $wT=-T$.
Applying $w$ to the defining equality for $\Omega_T$
gives $w\Omega_T=\Omega_T$. In particular, $wM=M$.

Since $w\in W_I$ fixes $X_I$ pointwise, we have
\[
 (w\xi-\xi,y)=(\xi,w^{-1}y-y)=0
 \qquad(y\in X_I).
\]
Thus $w\xi-\xi\in X_I^\perp=\Span_\R I$, so we
may write
\[
 w\xi=\xi+\sum_{\theta\in I}c_\theta\theta.
\]
Since $\xi\notin I$, the coefficient of $\xi$ is $1$.
Hence $w\xi$ is a positive root and $c_\theta\geq0$
for every $\theta\in I$.
Moreover, since $w^{-1}I=-I$, we have
\begin{equation}\label{positivepairing}
 (w\xi,\theta)=(\xi,w^{-1}\theta)\geq0
 \qquad(\theta\in I).
\end{equation}

We claim that every vertex on the path from $\xi$
to $\eta$ has a positive coefficient in $w\xi$.
Otherwise, let $\theta$ be the first vertex on
this path whose coefficient is zero.
Then $\theta\in I$ and its predecessor has positive
coefficient. Since the predecessor is adjacent to
$\theta$ and distinct simple roots have nonpositive
inner product, we obtain $(w\xi,\theta)<0$,
contrary to \eqref{positivepairing}.

In particular, $c_\eta>0$. Since $\xi\in M$ and
$wM=M$, we have
\[
 c_\eta\eta
 =w\xi-\xi-\sum_{\alpha\in T}c_\alpha\alpha\in M.
\]
This contradicts the choice of $\eta$ and proves
Claim~2.

\medskip
We now verify Green's condition.
Fix $\alpha\in T$ and put $U=T\setminus\{\alpha\}$.
By Claim~1, $b(U)=b(T)$. Hence
Corollary~\ref{drop} and the calculation in the
proof of Proposition~\ref{step2}
(see \eqref{step} and \eqref{omega}) give
\[
 0=|\A^{X_U}|-|\A^{X_T}|-\frac h2
   =\sum_{\beta\in\Omega_U^+\setminus\{\alpha\}}
        (\widehat\alpha,\widehat\beta)^2.
\]
Consequently,
\begin{equation}\label{greenorth}
 \beta\in\Omega_U,\quad (\alpha,\beta)\ne0
 \quad\Longrightarrow\quad \beta=\pm\alpha.
\end{equation}

Suppose that some $\gamma\in\Phi^+\setminus T$
is nonorthogonal to $\alpha$ and orthogonal to $U$.
Since $\Phi_{X_T}^+=T$, we have
$\gamma\notin\Span_\R T=X_T^\perp$.
By Claim~2, there exists $\beta\in\Omega_T$ such
that $(\gamma,\beta)\ne0$.

We have $\Omega_T\subseteq\Omega_U$.
Indeed, intersecting the defining equality for
$\beta\in\Omega_T$ with $\Span_\R(U\cup\{\beta\})$
removes precisely the roots $\pm\alpha$, since
$\alpha$ is orthogonal to $U\cup\{\beta\}$.
Since $s_\gamma$ fixes $U$ pointwise, it preserves
$\Omega_U$. Thus $s_\gamma\beta\in\Omega_U$.
As $\beta\perp\alpha$, we obtain
\[
 (s_\gamma\beta,\alpha)
 =-(\beta,\gamma^\vee)(\gamma,\alpha)\ne0.
\]
By \eqref{greenorth}, $s_\gamma\beta=\pm\alpha$.
It follows that
\[
 \gamma\in\Span_\R\{\alpha,\beta\}
 \subseteq\Span_\R(T\cup\{\beta\}).
\]
This contradicts
\[
 \Phi\cap\Span_\R(T\cup\{\beta\})
 =\Phi_{X_T}\sqcup\{\pm\beta\},
\]
since $\gamma\notin\Phi_{X_T}$ and
$\gamma\ne\pm\beta$.
Thus $T$ is strongly orthogonal.
\end{proof}

\begin{remark}\label{greenbase}
Green's condition can equivalently be stated as
requiring that no root in
$\Phi\setminus\{\pm\alpha\mid\alpha\in T\}$
be nonorthogonal to exactly one member of $T$.
Thus it is invariant under the action of $W$ and
under changing the signs of individual roots.

In particular, suppose that $\Phi$ is irreducible and that $T$
is a base of a parabolic subsystem of type $A_1^q$ with $2q\leq\ell$. Then $T$
extends to a base of $\Phi$ by Section~\ref{arrsys}.
By Proposition~\ref{greensimple}, we may check Green's
condition in any such base.
\end{remark}

We can now describe the exponents of arbitrary
$A_1^q$ restrictions in terms of Green's strongly
orthogonal sets.
For a set $P$ of mutually orthogonal positive roots, put
\[
 g(P):=\max\{\,|J|\mid J\subseteq P,\
 J\text{ contains no strongly orthogonal subset}\,\}.
\]

\Needspace{11\baselineskip}
\begin{corollary}\label{RO}
Let $\Phi$ be irreducible and let $P\subseteq\Delta$
consist of $q$ mutually orthogonal roots. Then
\begin{enumerate}
\item[\upshape(i)]
We have
\[
 b(P)=\min\{g(P),\lfloor\ell/2\rfloor\}.
\]
\item[\upshape(ii)]
The exponents of $\A^{X_P}$ are given by
\[
 \exp(\A^{X_P})
 =\{e_1,\ldots,e_{\ell-g(P)}\}
 \setminus\{\underbrace{h/2,\ldots,h/2}_{q-g(P)}\}.
\]
\end{enumerate}
\end{corollary}

\begin{proof}
(i) We first show that for every $J\subseteq P$
with $2|J|\leq\ell$,
\begin{equation}\label{greenmatching}
 b(J)=|J|
 \quad\Longleftrightarrow\quad
 J\text{ contains no strongly orthogonal subset}.
\end{equation}

Suppose that $b(J)=|J|$. Choose a matching in
$\Gamma_J$ covering $J$.
For any nonempty $T\subseteq J$, apply
Lemma~\ref{forest} to the set of partners of $T$
and to $T$. Some partner is adjacent to exactly
one member of $T$. Hence $T$ is not strongly
orthogonal.

Suppose that $b(J)<|J|$. Choose $T\subseteq J$
minimal under inclusion subject to $b(T)<|T|$.
Such a subset exists since $J$ itself has this
property. By minimality, $T$ is nonempty and
\[
 b(T\setminus\{\alpha\})=|T|-1
 \qquad(\alpha\in T).
\]
If some $\eta\in\Delta\setminus T$ had $\alpha$
as its only neighbor in $T$, take a matching in
$\Gamma_{T\setminus\{\alpha\}}$ covering
$T\setminus\{\alpha\}$.
This matching uses neither $\alpha$ nor $\eta$,
since $T$ is independent and $\eta$ has no neighbor
in $T\setminus\{\alpha\}$.
Adding the edge $\{\alpha,\eta\}$ would give a
matching covering $T$, a contradiction.
Since $2|T|\leq2|J|\leq\ell$,
Proposition~\ref{greensimple} shows that $T$ is
strongly orthogonal.
This proves \eqref{greenmatching}.

Now let $J$ consist of the vertices of $P$ covered
by a maximum matching in $\Gamma_P$.
Then $b(J)=|J|=b(P)$ and $2|J|\leq\ell$.
By \eqref{greenmatching}, we have
\[
 b(P)\leq\min\{g(P),\lfloor\ell/2\rfloor\}.
\]

For the reverse inequality, choose $J\subseteq P$
of cardinality $g(P)$ containing no
strongly orthogonal subset. Any subset of $J$ has
the same property. Take $J'\subseteq J$ with
\[
 |J'|=\min\{g(P),\lfloor\ell/2\rfloor\}.
\]
By \eqref{greenmatching} and \eqref{mono}, we have
\[
 \min\{g(P),\lfloor\ell/2\rfloor\}
 =|J'|=b(J')\leq b(P).
\]
This proves (i).

\medskip
\noindent
(ii) If $g(P)=b(P)$, the assertion follows from
Theorem~\ref{restrictions}(i).

Suppose that $g(P)>b(P)$. By (i),
$b(P)=\lfloor\ell/2\rfloor$.
Since every edge of $\Gamma_P$ has an endpoint
outside $P$, we have $b(P)\leq\ell-q$.
Thus
\[
 \lfloor\ell/2\rfloor=b(P)<g(P)\leq q
 \leq\ell-b(P)=\lceil\ell/2\rceil.
\]
It follows that $\ell$ is odd and
\[
 q=g(P)=b(P)+1=\frac{\ell+1}{2}.
\]
Thus $q-g(P)=0$, and \eqref{basic} gives $e_q=h/2$.
Theorem~\ref{restrictions}(i) now gives
\[
 \begin{aligned}
 \exp(\A^{X_P})
 &=\{e_1,\ldots,e_q\}\setminus\{h/2\}\\
 &=\{e_1,\ldots,e_{q-1}\}=\{e_1,\ldots,e_{\ell-g(P)}\}.
 \end{aligned}\qedhere
\]
\end{proof}

For irreducible $\Phi$ and any flat $X$ of type $A_1^q$, the set
$\Phi_X^+$ is a base of $\Phi_X$ and hence extends
to a base of $\Phi$. Thus the formula in
Corollary~\ref{RO}(ii) holds for $\A^X$ with
$g(P)$ replaced by $g(\Phi_X^+)$.
By Remark~\ref{greenbase}, this number is independent
of the choice of the positive system.

\Needspace{6\baselineskip}
\begin{remark}\label{greenexamples}
The numbers $b(P)$ and $g(P)$ can differ.
In type $B_3$, take
\[
 P=\{\varepsilon_1-\varepsilon_2,\varepsilon_3\}
\]
in the usual base \cite[\S2.10]{Hum}.
The remaining simple root
$\varepsilon_2-\varepsilon_3$ is nonorthogonal
to both members of $P$.
However, the positive root $\varepsilon_1$ is
nonorthogonal to exactly one member of $P$.
Thus neither singleton nor $P$ is strongly
orthogonal, and
\[
 b(P)=1,\qquad g(P)=2.
\]
This also shows that the bound on the cardinality
in Proposition~\ref{greensimple} and
\eqref{greenmatching} is needed in general.

Here $\exp(\A)=\{1,3,5\}$ and $h/2=3$.
Theorem~\ref{restrictions}(i) omits the largest
exponent $5$ and one copy of $h/2=3$, whereas
Corollary~\ref{RO}(ii) omits the two largest
exponents $5$ and $3$. Thus both formulas give
\[
 \exp(\A^{X_P})=\{1\}.
\]

Now let $P\subseteq\Delta$ be independent, $q=|P|$ and $s=\nu(\Gamma)$.
If $q\leq s$, Theorem~\ref{extension} and
Corollary~\ref{RO}(i) show that $X_P$ lies on a
witness if and only if $P$ contains no
strongly orthogonal subset.

Here the condition $q\leq s$ cannot be replaced
by $2q\leq\ell$. Indeed, in type $D_4$, let $P$
consist of two leaves. Then
\[
 q=2,\qquad \ell=4,\qquad b(P)=s=1.
\]
By Proposition~\ref{greensimple}, $P$ is strongly
orthogonal. Nevertheless, $X_P$ lies on a witness
by Theorem~\ref{extension}.

Finally, let $P=\{\alpha,\beta\}$.
Since neither singleton is strongly orthogonal,
we have
\[
 g(P)=
 \begin{cases}
 1,&\text{if $\alpha,\beta$ are relatedly orthogonal},\\
 2,&\text{otherwise}.
 \end{cases}
\]
Thus Corollary~\ref{RO}(ii) recovers
\cite[Thm.~1.5]{ATT} for Weyl arrangements.
Moreover, if $\alpha,\beta$ are relatedly
orthogonal, then $b(P)=1$ by
Corollary~\ref{RO}(i), so \eqref{null} shows
that $h/2$ is an exponent, as in
\cite[Thm.~4.8]{ATT}.
\end{remark}

\section*{Acknowledgments}
In 2015, when the author was a master's student at
Hokkaido University, Professor Hiroaki Terao introduced him to the
Orlik--Solomon--Terao conjecture on accuracy for Weyl arrangements.
The author is indebted to Professor Terao for this introduction and for
several discussions that helped shape the ideas in this paper.

\section*{Disclosure of AI use}
The author first constructed and verified a simple-root witness
separately for each irreducible Weyl type. He proved most of the
auxiliary results by case-free methods. He used ChatGPT to help find the missing uniform
arguments, explore further consequences, check references,
prepare the \LaTeX{} source, and proofread the manuscript.
The author has checked the proofs and reviewed the entire
manuscript. He takes full responsibility for its contents.

\clearpage
\renewcommand{\bibliofont}{\fontsize{9.25}{10.3}\selectfont}
\bibliographystyle{abbrv}
\bibliography{references}

\end{document}